\documentclass[11pt,reqno]{amsart}
\usepackage[T1]{fontenc}
\usepackage[utf8]{inputenc}
\usepackage[margin=1in]{geometry}
\usepackage{libertine}
\usepackage[libertine]{newtxmath}
\usepackage{amsmath,amsthm,microtype}
\usepackage{booktabs,array,tabularx,xcolor}
\usepackage[font=small,labelfont=bf,labelsep=period]{caption}
\usepackage[numbers,sort&compress]{natbib}
\usepackage{tikz}
\usetikzlibrary{arrows.meta}
\definecolor{PaperBlue}{HTML}{1D4E89}
\usepackage[colorlinks=true,linkcolor=PaperBlue,citecolor=PaperBlue,urlcolor=PaperBlue,
  pdftitle={Symmetry oracles for integer factoring},
  pdfauthor={Avah Banerjee}]{hyperref}

\makeatletter
\def\section{\@startsection{section}{1}{\z@}%
  {1.35\linespacing\@plus.4\linespacing}{.55\linespacing}%
  {\normalfont\large\bfseries}}
\def\subsection{\@startsection{subsection}{2}{\z@}%
  {1.0\linespacing\@plus.3\linespacing}{.35\linespacing}%
  {\normalfont\normalsize\bfseries}}
\def\paragraph{\@startsection{paragraph}{4}{\z@}%
  {.65\linespacing\@plus.2\linespacing}{-0.6em}%
  {\normalfont\normalsize\bfseries}}
\makeatother

\providecommand{\Description}[1]{}
\providecommand{\doi}[1]{\href{https://doi.org/#1}{doi:\nolinkurl{#1}}}
\newtheorem{theorem}{Theorem}
\newtheorem{lemma}[theorem]{Lemma}
\newtheorem{proposition}[theorem]{Proposition}

\theoremstyle{definition}

\newtheorem{remark}[theorem]{Remark}

\newcommand{\Sym}{\operatorname{Sym}}
\newcommand{\GL}{\operatorname{GL}}
\newcommand{\Aut}{\operatorname{Aut}}

\newcommand{\rank}{\operatorname{rank}}
\newcommand{\F}{\mathbb F}
\newcommand{\Z}{\mathbb Z}
\newcommand{\Q}{\mathbb Q}
\newcommand{\R}{\mathbb R}
\newcommand{\C}{\mathbb C}
\newcommand{\GI}{\textsc{gi}}
\newcommand{\IF}{\textsc{if}}
\newcommand{\poly}{\operatorname{poly}}

\newcommand{\Norm}{\operatorname{Norm}}

\newcommand{\lcm}{\operatorname{lcm}}

\newcommand{\eps}{\varepsilon}
\title[Symmetry oracles for integer factoring]{Symmetry oracles for integer factoring}
\author{Avah Banerjee}
\address{Semiqlassical, Inc., Berkeley, CA}

\begin{document}
\begin{abstract}
We study two questions about representing arithmetic symmetries. Which
symmetry decisions suffice for integer factoring, and how many vertices
does an ordinary graph need to retain a prescribed action? We give
deterministic quasipolynomial-time Turing reductions from complete factoring
to deciding whether explicit unmarked commutative finite free algebras
over $\mathbb{Z}/N$ admit an automorphism of determinant $-1$, and from splitting a
product of two distinct odd primes to determinant-one comparisons of
promised-isomorphic finite \'etale algebras. The time bounds assume unit-cost
oracle access. An order-five symmetry test decides whether at least one
hidden prime splits in both cubic fields. Converting the arithmetic oracle queries to ordinary
graph isomorphism within a quasipolynomial total time budget remains open.
For $q\in\{3,5\}$ and $d\ge2$, the minimum is $2(q^d-1)$ vertices among
simple undirected graphs containing the nonzero vectors of $\mathbb{F}_q^d$
as an invariant set with induced action exactly $\mathrm{GL}(d,q)$. The
restriction map may have an arbitrary kernel. A connected evaluation graph
attains the minimum. For every odd prime power $q$ and $d\ge2$, the same
construction realizes the semilinear action $\Gamma L(d,q)$ on $2(q^d-1)$
vertices. A signed adjacency rank argument yields the lower bound and a weighing
matrix at equality. We also prove sharp split-pattern and nonabelian
representation bounds and rank bounds for orientation oracles. We used
Lean to check the geometric results and the finite oracle models, including
explicit bounds on searches and query sizes.
\end{abstract}

\maketitle

\section{Introduction}

Which arithmetic symmetry decisions suffice for factoring? How many
vertices does a graph need to retain a prescribed action? Babai's
quasipolynomial-time graph isomorphism algorithm~\cite{Babai,Fix} motivates
a reduction to ordinary graphs. Kayal and Saxena~\cite{Rings} reduce both
factoring and graph isomorphism to counting finite-ring automorphisms. Their
distinction between decision, search and counting motivates our
determinant-constrained decision oracles. Grochow, Qiao, Stange and
Sun~\cite{Tensors} establish completeness results for tensor-isomorphism
classes over commutative rings, providing context for the multiplication-table
queries studied here.

For a given symmetry question, a \emph{decision}
representation requires the graph isomorphism test to return the right bit. A
\emph{prescribed-action} representation requires the graph automorphism group
to act on a retained set of vertices by exactly the specified permutations.
We establish the first step from factoring to algebraic symmetry decisions.
Replacing these queries with ordinary graph comparisons within a
quasipolynomial total time budget remains open
(Figure~\ref{fig:reduction-path}).

\begin{figure}[t]
  \centering
  \begin{tikzpicture}[
    problem/.style={draw=black!40, fill=black!3,
      minimum height=10mm, inner xsep=3mm, align=center, font=\small},
    reduction arrow/.style={line width=.8pt, -{Stealth[length=2.5mm]}},
    status/.style={font=\footnotesize\bfseries, above=2pt},
    cost/.style={font=\footnotesize, below=2pt, align=center},
  ]
    \node[problem, text width=22mm] (factoring) at (0,0)
      {Integer\\factoring};
    \node[problem, text width=32mm] (oracle) at (6.1,0)
      {Arithmetic\\symmetry decision};
    \node[problem, text width=29mm] (graph) at (12.9,0)
      {Ordinary graph\\isomorphism};
    \draw[reduction arrow, PaperBlue] (factoring.east) -- (oracle.west)
      node[midway, status] {Proved}
      node[midway, cost] {\(\exp(O((\log L)^2))\)\\with unit-cost oracle access};
    \draw[reduction arrow, densely dashed] (oracle.east) -- (graph.west)
      node[midway, status] {Open}
      node[midway, cost] {\(\exp((\log L)^{O(1)})\)\\total-time target};
  \end{tikzpicture}
  \caption{The proved reduction (Theorem~\ref{thm:anchor}) and the open
    graph step, with input bit length $L$. The total-time target includes
    constructing the graph queries, deciding them, and interpreting the
    answers.}
  \label{fig:reduction-path}
  \Description{Three boxes read integer factoring, arithmetic symmetry
    decision, and ordinary graph isomorphism. The solid arrow is proved
    and carries the time bound with unit-cost oracle access. The dashed
    arrow is open and carries a quasipolynomial total-time target.}
\end{figure}

Our contributions are of three kinds.

\paragraph{Reductions to symmetry oracles.}
We write $\Z/N$ for $\Z/N\Z$. The reduction's time bound includes writing
queries and processing answers, with each oracle call charged one step.
Computing the answers is a separate cost.

\begin{theorem}[Anchor reflection]\label{thm:anchor}
For an integer $N>1$ of bit length $L$, complete factoring has a deterministic
$\exp(O((\log L)^2))$-time Turing reduction to the following decision. Given
a modulus $M>1$ and the unmarked multiplication table of one commutative
finite free $\Z/M$-algebra, does the algebra admit a $\Z/M$-algebra
automorphism of determinant $-1$ modulo $M$?
Equivalently, compare the table with itself after exchanging two basis vectors
and ask for a determinant-one isomorphism. Each comparison is guaranteed to
admit a $\Z/M$-algebra isomorphism. The ordered bases specify the tables and
the determinant. The decoder receives only decision bits.
\end{theorem}

The shifted-prime bound of Adleman, Pomerance and Rumely (APR)~\cite{APR}
controls the public exponent search. The cyclotomic theory presented by
Washington~\cite{Washington} supplies cyclic subfields representing the
character coordinates. Integral tags encode the split-test condition in
the unmarked tables. The decoder recovers the factors from the decision
bits. The finite \'etale description by Galois sets~\cite{Etale} underlies
both the orientation comparisons and the order-five test for joint cubic
splitting.

\paragraph{Sharp bounds for prescribed actions.}
Frucht~\cite{Frucht} established that finite groups can be realized as
automorphism groups of graphs. Jaffke, de Oliveira Oliveira and
Tiwary~\cite{embedding} formulate graph embeddings of prescribed permutation
groups and relate their size and structural parameters to succinct
representations. Anders, Penschuck and Schweitzer~\cite{Anders} study the
compression of a supplied graph with recoverable symmetries. Our minimization
ranges over graphs inducing a given action on the original vertices.
The bipartite part of our construction is the unimodular graph whose
spectrum Nica~\cite{Nica} computes. Qiao, Du and Koolen~\cite{Qiao} study
the corresponding affine-hyperplane incidence in group-divisible designs.
We add an opposite-pair matching on the vector side and use the fundamental
theorem of affine geometry~\cite{Scherk} to identify the full induced action.

\begin{theorem}[Minimum graph size]\label{thm:minimum}
Let $q\in\{3,5\}$, let $V=\F_q^d$ with $d\ge2$, let
$X=V\setminus\{0\}$, and put $n=q^d-1$. Among finite simple undirected graphs
$\Gamma$ containing $X$ as an invariant vertex set and satisfying
$\Aut(\Gamma)|_X=\GL(V)$, the minimum number of vertices is $2n$. A connected
uncolored graph attains the minimum with a unique extension of each linear
map. The lower bound allows an arbitrary kernel of restriction.
\end{theorem}

The minimum requires one auxiliary vertex per retained vector.
Proposition~\ref{prop:construction} gives a graph of the same size for the
semilinear action at every odd prime power. The lower bound uses the rank
of the signed adjacency matrix between opposite pairs and auxiliary
vertices. At equality it yields a weighing matrix, of weight $q^{d-1}$ for
our construction. Over $\F_3$ in dimension three, the projective incidence
graph and the evaluation graph have the same automorphism group order
$11{,}232$ and different centers (see Gill~\cite{Gill} for the projective
group order).

\paragraph{Sharp thresholds, representations, and obstructions.}
We also prove sharp bounds for the specific observation, representation,
and compiler models defined in the paper (summarized in
Table~\ref{tab:overview}). For the fixed menu of Boolean split tests,
Theorem~\ref{thm:threshold} identifies the exact prime-count threshold
below which joint histograms of arity at most $h$ determine the full
multiset of split patterns. Propositions~\ref{prop:blocking}--\ref{prop:etale}
and~\ref{prop:rank6}--\ref{prop:menu} establish matching lower bounds for
single-polynomial root tests, $G$-set conjugacy, fixed abelian \'etale
algebras, and fixed test menus. For the nonabelian lift of the APR query,
Theorems~\ref{thm:heisenberg} and~\ref{thm:universal} give sharp
irreducible-degree bounds ($r^h$ and $r^{\lceil h/2\rceil}$), attained by
finite Heisenberg representations, together with rational existence criteria
via Koch's presentation~\cite{Koch} and explicit degree-nine examples.

For semiprime splitting, Theorem~\ref{thm:orientation} gives an
$L^{O(\log\log L)}$-time Turing reduction to determinant-one comparisons
of promised-isomorphic finite \'etale algebras, accompanied by rank bounds
(Propositions~\ref{prop:orientation-rank} and~\ref{prop:orientation-erase}).
Finally, Section~\ref{sec:obstructions} establishes obstructions in three
settings: monomial bases and functorial finite-graph descent for cyclic
algebras (Propositions~\ref{prop:monomial} and~\ref{prop:descent}),
equality-only graph compilers with opaque arithmetic inputs
(Theorem~\ref{thm:opaque}, quantifying factor leakage in the spirit of
Jager and Schwenk~\cite{Jager}), and marked modular codes with supplied
sparse checks (Proposition~\ref{prop:sparse}, extending projector-based
code equivalence~\cite{Projector} via Weisfeiler--Leman refinement
\cite{DawarVagnozzi}).

\begin{table}[t]
  \centering
  \footnotesize
  \setlength{\tabcolsep}{4pt}
  \renewcommand{\arraystretch}{1.15}
  \begin{tabularx}{\textwidth}{@{}llp{4.3cm}>{\raggedright\arraybackslash}X@{}}
    \toprule
    Result & Sec. & Model / Task & Main statement \& scope \\
    \midrule
    Theorem~\ref{thm:anchor} & \ref{sec:anchor} & Unmarked $\Z/M$-algebra $\det=-1$ oracle & Complete factoring in $\exp(O((\log L)^2))$ time (unit-cost oracle) \\
    Theorem~\ref{thm:orientation} & \ref{sec:orientation} & Promised-isomorphic $\det=+1$ oracle & Semiprime splitting in $L^{O(\log\log L)}$ time (unit-cost oracle) \\
    Order-$5$ criterion & \ref{sec:joint} & Unmarked rank-$6$ cubic product $A_1\times A_2$ & Order-$5$ automorphism $\iff$ some $p\mid N$ splits in both cubics \\
    \midrule
    Theorem~\ref{thm:minimum}, Prop.~\ref{prop:construction} & \ref{sec:geometry} & Prescribed action on $X=\F_q^d\setminus\{0\}$ & Min $2(q^d-1)$ vertices for $\GL(d,q)$, $q\in\{3,5\}$ (arbitrary kernel); $\Gamma L(d,q)$ for odd $q$ \\
    \midrule
    Props.~\ref{prop:blocking}--\ref{prop:etale} & \ref{sec:anchor} & Fixed polynomial / $G$-set / abelian \'etale & Root deg $\ge r(1+h(r-1))$; conjugacy $\ge r^{h+1}$; no abelian odd-aut test \\
    Props.~\ref{prop:orientation-rank}--\ref{prop:orientation-erase} & \ref{sec:orientation} & Unoriented $C_r^2$-sets / high-rank $C_r^d$ & Min rank $r\lceil(r-1)/4\rceil$; rank $>r+1$ erases orientation signal \\
    Props.~\ref{prop:rank6}--\ref{prop:menu} & \ref{sec:joint} & Joint cubic faithful set / fixed menu & Min rank $6$; balanced semiprimes fool any fixed root/\'etale menu \\
    Theorem~\ref{thm:threshold} & \ref{sec:threshold} & Arity-$h$ Boolean split histograms & Unique below $s_*=2^{h-1}(1+(r-1)^h)$ primes; ambiguous at $s_*$; arity $h+1$ suffices \\
    Theorems~\ref{thm:heisenberg}--\ref{thm:universal} & \ref{sec:heisenberg} & Fixed / auxiliary conjugacy lifts & Sharp irrep degrees $r^h$ (abelian) and $r^{\lceil h/2\rceil}$ (general auxiliary $\Gamma$) \\
    Props.~\ref{prop:monomial}--\ref{prop:descent} & \ref{sec:obstructions} & Cyclic-algebra bases / functorial descent & Monomial reversal iff $c\in(\Q^\times)^r$; inner forms of $M_r$ have identical descended graph \\
    Theorem~\ref{thm:opaque} & \ref{sec:obstructions} & Opaque-input equality-only compiler & Simulator extracts factor via $\gcd$ with prob.\ $\ge \frac12(1-\eps_+-\eps_-)$ \\
    Proposition~\ref{prop:sparse} & \ref{sec:obstructions} & Marked modular code with sparse checks & Lists all multipliers or splits $N$ in $\poly(L,r,m)(2r)^{O(w)}$ time (any hull/distance) \\
    \bottomrule
  \end{tabularx}
  \caption{Overview of the positive reductions, prescribed-action graph bounds, and model-specific thresholds and obstructions. All 22 labeled theorems, propositions, and lemmas have companion Lean formalizations (Section~\ref{sec:formalization}).}
  \label{tab:overview}
\end{table}

\paragraph{Formal verification.}
Lean 4~\cite{Lean4} supplies the proof checker and Mathlib~\cite{Mathlib}
the foundational mathematical library. We use Tau Ceti's formalizations
of prime distribution and Chebotarev~\cite{TauCetiLean}, and Nyll's class
field theory library for reciprocity, Kronecker--Weber and Brauer
localization~\cite{NyllLean}. The formal analytic argument uses
Dirichlet $L$-function nonvanishing from the community GRH
development~\cite{DirichletGRHLean}, maintained from the proof by Levent
Alp\"oge with Claude, combined with classical analytic progression
methods~\cite{MontgomeryVaughan}. The formal reduction results establish
correctness given correct oracle answers and prove explicit bounds on
finite work counts.

\paragraph{Organization.}
Section~\ref{sec:model} sets up the computational models, cost accounting,
and APR coordinates. Sections~\ref{sec:anchor}--\ref{sec:joint} present the
positive symmetry-oracle reductions: complete factoring from unmarked automorphisms of determinant $-1$ (Section~\ref{sec:anchor}), semiprime
splitting from promised-isomorphic orientation comparisons
(Section~\ref{sec:orientation}), and the order-five criterion for joint
cubic splitting (Section~\ref{sec:joint}). Section~\ref{sec:geometry} proves
the sharp graph-size theorem for prescribed linear actions.
Sections~\ref{sec:threshold}--\ref{sec:obstructions} establish the
histogram thresholds, nonabelian representation bounds, and structural and
compiler obstructions. Section~\ref{sec:formalization} states the scope of
the Lean verification, and Section~\ref{sec:conclusion} concludes.

\section{The model and the cost accounting}\label{sec:model}

Let $\IF$ denote the task of producing the prime factorization of a positive
integer written in binary. Let $\GI$ ask whether two explicitly given finite
simple undirected graphs are isomorphic. A Turing reduction may ask several
oracle questions and adapt later questions to earlier answers.

For the arithmetic reductions, the oracle decides the stated algebraic
question on an explicit query, with a correct answer charged at unit cost.
The reduction pays for preparing and writing every query and for all
computation on the answers. To obtain an end-to-end time bound, one would
also need to bound the cost of implementing the oracle.

Throughout the paper, $L=\lceil\log_2(N+1)\rceil$ denotes the bit length of
the integer input $N>1$. If ordinary graph isomorphism is used to implement a
set of queries, let $q_{\GI}$ be the number of graph comparisons and $m_i$
the total encoded bit length of the $i$th graph pair. The end-to-end cost is
\[
 T_{\rm prepare}+\sum_{i=1}^{q_{\GI}} T_{\GI}(m_i)+T_{\rm interpret}+T_{\rm verify}.
\]
Preparation includes generating and writing all inputs. Randomized claims
must specify whether the bound covers retries in expectation or holds with a
stated success probability. Babai's theorem with its correction~\cite{Babai,Fix}
gives quasipolynomial time on explicit graphs. If the total work outside
the graph solver, every $m_i$, and $q_{\GI}$ are bounded by
$\exp((\log L)^{O(1)})$, then the displayed cost is also
$\exp((\log L)^{O(1)})$.

This accounting explains why graph size and total time can tell different
stories. A computation can determine a bit first and report it by choosing
between two constant graph pairs. That is a correct representation of the
decision. To tell what the graph comparison contributed, one must also
describe the work that determined which pair to write.

\paragraph{Prescribed actions.}
For a finite set $X$ and a permutation group $G\le\Sym(X)$, a graph $\Gamma$
containing $X$ as an invariant vertex set \emph{realizes} $G$ on $X$ if
$\Aut(\Gamma)|_X=G$. This is the prescribed permutation-group embedding model
of Jaffke, de Oliveira Oliveira and Tiwary~\cite{embedding}. Merely realizing
an abstractly isomorphic group is a different minimization problem.

\paragraph{Finite \'etale algebras.}
For $R=\Z/N\Z$ with $N$ odd, a finite \'etale $R$-algebra decomposes into
finite \'etale algebras over the rings $\Z/p^e\Z$ for the exact prime powers
$p^e$ dividing $N$. Over a finite field, a finite \'etale algebra is a
product of finite field extensions. Its base-field automorphism group is
the centralizer of the Frobenius permutation on its geometric
points~\cite{Etale}. We use this description throughout.

\paragraph{APR coordinates.}
For an input $N>1$ of bit length $L$, use the shifted-prime bound in
APR~\cite{APR} with a squarefree exponent $t=L^{O(\log\log L)}$ and
\[
 S=\prod_{\substack{\ell-1\mid t\\\ell\ \mathrm{prime}}}\ell>N^2.
\]
The stronger product bound permits recovery of the integer square of a hidden
prime. Searching squarefree exponents and the associated shifted primes uses
only public arithmetic, since every such $\ell$ is at most $t+1$. Factors of
$2$ and shifted primes dividing the modulus can be handled directly. For each
odd prime $r\mid t$ and each shifted prime $\ell\equiv1\pmod r$, fix a primitive
root $g_\ell$ and define the coordinate
\[
 v_{r,\ell}(p)=\log_{g_\ell}(p\bmod\ell)\pmod r
\]
for a hidden prime $p\mid N$. The vector $w=v(N)$ is public. The APR decoder
recovers the projective classes of the vectors $v(p)$ from splitting
answers, and then recovers the factors by CRT and exponentiation.

\section{Factoring from the orientation of one unmarked ring}\label{sec:anchor}

We prove Theorem~\ref{thm:anchor}. At a high level, the reduction runs in
three stages (Figure~\ref{fig:anchor-pipeline}): (i)~use public APR
coordinates (Section~\ref{sec:model}) to formulate emptiness queries for
linear constraints on the hidden prime character vectors; (ii)~encode each
emptiness query as a single unmarked $\Z/N$-algebra $\mathcal{B}$ built from
a pencil of cyclic \'etale algebras paired with distinct odd-order integral
tags $T_{5+2j}$, so that $\mathcal{B}$ admits an automorphism of determinant $-1$
precisely when the query bucket is empty; and (iii)~sweep a public
polynomial-evaluation decoder over the oracle answers to recover every hidden
prime's projective APR coordinates, then reconstruct the factors by CRT and
powering.

\begin{figure}[t]
  \centering
  \resizebox{\textwidth}{!}{%
  \begin{tikzpicture}[
    font=\footnotesize,
    stage/.style={draw=black!45, fill=black!2,
      minimum height=18.5mm, inner xsep=2.2mm, inner ysep=2mm, align=center},
    oracle/.style={draw=PaperBlue, fill=PaperBlue!8,
      minimum height=18.5mm, inner xsep=2.2mm, inner ysep=2mm, align=center},
    branch/.style={draw=black!30, fill=white,
      inner xsep=2.5mm, inner ysep=2mm, align=left},
    arr/.style={line width=.8pt, -{Stealth[length=2.2mm]}},
  ]
    % Main 4-stage pipeline (uniform height, zero awkward line breaks)
    \node[stage, text width=35mm] (s1) at (0,0)
      {\textbf{1. APR bucket query}\\[1pt]$(a,f_1,\dots,f_h)\in\F_r^{1+h}$\\[1pt]empty $\Leftrightarrow a=0\text{ or }f\ne 0$};
    \node[stage, text width=39mm] (s2) at (4.55,0)
      {\textbf{2. Tagged pencil algebra}\\[1pt]$\mathcal{B}=\prod_{j=0}^{b-1}(K_j\otimes T_{5+2j})$\\[1pt]$b=1+h(r-1)$ unmarked gates};
    \node[oracle, text width=34mm] (s3) at (9.15,0)
      {\textbf{3. Orientation oracle}\\[1pt]$\exists\,\varphi\in\Aut_{\Z/N}(\mathcal{B})$\\[1pt]with $\det\varphi=-1\bmod N$?};
    \node[stage, text width=36mm] (s4) at (13.65,0)
      {\textbf{4. Public decoder}\\[1pt]Poly.\ sweep over $K/\F_r$\\[1pt]CRT \& powering $\to p\mid N$};

    \draw[arr] (s1.east) -- (s2.west);
    \draw[arr, PaperBlue] (s2.east) -- (s3.west);
    \draw[arr, PaperBlue] (s3.east) -- (s4.west)
      node[midway, above=1pt, font=\scriptsize, PaperBlue] {bit};

    % Local fiber dichotomy underneath stages 2 and 3
    \node[branch, text width=69mm] (no) at (3.00,-2.60)
      {\textbf{Bucket nonempty $\Rightarrow$ NO:} Some $p\mid N$ has $a(p)\ne 0$, $f(p)=0$.
       Every gate $K_j$ is inert at $p$; distinct nilpotency indices $6+2j$ block
       factor swaps and $|\Aut(T_{5+2j})|$ is odd (Lemma~\ref{lem:tag}), so
       $|\Aut(\mathcal{B}_p)|$ is odd.};
    \node[branch, draw=PaperBlue!55, fill=PaperBlue!3, text width=69mm] (yes) at (10.70,-2.60)
      {\textcolor{PaperBlue}{\textbf{Bucket empty $\Rightarrow$ YES:}} Every $p\mid N$ splits
       some gate $K_j$. Swapping two copies of its odd-rank tag $T_{5+2j}$ at each
       $p^e\parallel N$ gives local determinant $-1$, and CRT glues these into a
       global $\det=-1$ automorphism.};

    \draw[arr, black!55] (s2.south) -- ++(0,-0.32) -| (no.north);
    \draw[arr, PaperBlue] (s3.south) -- ++(0,-0.32) -| (yes.north);
  \end{tikzpicture}}
  \caption{Architecture of the anchor-reflection reduction
    (Theorem~\ref{thm:anchor}). Distinct odd-order tags $T_{5+2j}$ convert
    bucket emptiness across all hidden primes into the existence of an
    automorphism of determinant $-1$ of one unmarked $\Z/N$-algebra
    $\mathcal{B}$.}
  \label{fig:anchor-pipeline}
  \Description{A four-box horizontal pipeline reads 1. APR bucket query,
    2. Tagged pencil algebra B, 3. Orientation oracle asking for a
    determinant minus-one automorphism, and 4. Public decoder recovering
    prime factors. Beneath stages 2 and 3, two boxes contrast the nonempty
    bucket case, where all gates are inert at some prime so the fiber
    automorphism group has odd order and the oracle returns NO, with the
    empty bucket case, where every prime splits some gate so swapping two
    odd-rank tag copies yields determinant minus-one and the oracle returns
    YES.}
\end{figure}

Fix an odd prime $r\mid t$. At an unknown prime divisor $p$ of $N$, let
$a\in\F_r$ be a chosen anchor character and $f=(f_1,\dots,f_h)\in\F_r^h$ the
values of the public homogeneous constraints, which may be dependent. Define
the associated \emph{APR bucket} to be the set of prime divisors $p\mid N$
satisfying $a(p)\ne0$ and $f(p)=0$. This bucket is empty precisely when every
prime $p\mid N$ satisfies
\[
 a=0\quad\text{or}\quad f\ne0.
\]
To express this condition using linear forms, observe that $a=0$ or $f\ne0$
holds if and only if at least one of the $b=1+h(r-1)$ forms $a$ and
$a-cf_i$, for $1\le i\le h$ and $c\in\F_r^\times$, vanishes. Each form gives
a cyclic \'etale table $K_j$ of prime rank $r$, with repetitions permitted. A zero form gives a split
rank-$r$ table and makes the query a tautology. A nonzero form gives a split
table at a prime exactly when the form vanishes there. To construct each gate, express the form in the public
prime-conductor characters. The rank-$r$ period table of an individual
conductor $\ell$ is computed by enumerating pairs of residues in its defining
cosets. For the signed cyclotomic orbit sums, multiplication uses
$\zeta^a\zeta^b=\zeta^{a+b}$ and the unit relation for $a+b=0$. Successive
conductors are combined by convolution of their rank-$r$ coefficient arrays, using at most $r^2$ terms
per multiplication coefficient at each merge. This keeps the intermediate
rank equal to $r$ even for a character with many active conductors. A direct
implementation fills the new array from the previous array, so it uses work
polynomial in $t$ and $L$.

\subsection{An integral tag with odd automorphism group}

To prevent an unmarked product of the $b$ pencil algebras from swapping
distinct factors or admitting spurious sign-reversing automorphisms at inert
fibers, we tensor each gate $K_j$ with a local integral ring $T_{5+2j}$
having odd rank, a distinct nilpotency index, and odd-order automorphism
group. For odd $m\ge5$ let $T_m$ be the integral commutative algebra
generated by $x,y$ with relations
\[
\begin{gathered}
 y^{m+1}=0,\qquad x^iy^{5-i}=0\ (1\le i\le5),\\
 x^3y=y^m,\qquad x^4=xy^3,\qquad x^2y^2=0.
\end{gathered}
\]
Its basis consists of $1,y,\dots,y^m$ and
$x,xy,x^2,xy^2,x^2y,x^3,xy^3$. Its rank is $m+8$, which is odd, and the
nilpotency index of its maximal ideal over a field is $m+1$. The normal forms
are integral: multiplying either nonzero degree-four relation by $x$ or $y$
gives zero on both sides. The two degree-four relations tie the linear
scaling of $x$ and $y$ so that no involution survives.

\begin{lemma}\label{lem:tag}
The automorphism group of $T_m$ over an odd finite field has odd order.
\end{lemma}

\begin{proof}
Write the linear parts of the images of $x$ and $y$ modulo the square of the
maximal ideal. The equation $x^m=0$ forces the linear part of the image of
$x$ to be $ux$, since every mixed term of degree at least five vanishes while
$y^m$ survives. Write the linear part of the image of $y$ as $vx+wy$ with
$u,w\ne0$. The pure-$y$ tail of the image of $x$ has valuation at least
$m-3$: the equation $xy^4=0$ multiplies that tail by a series starting at
$w^4y^4$. Consequently this tail cubed times the image of $y$ has order
greater than $m$. Comparing the $xy^3$ and $y^m$ terms in the image of
$x^3y=y^m$ gives $v=0$ and $u^3=w^{m-1}$, while comparing the $xy^3$
coefficient in $x^4=xy^3$ gives $u^3=w^3$. Thus
\[
 u^3=w^3=w^{m-1}\implies w^{m-4}=1,
\]
and since $m$ is odd both $m-4$ and $3$ are odd, so $u$ and $w$ have odd
order. The kernel of the action on the cotangent space is a $p$-group in
characteristic $p$: it acts trivially on every layer of the maximal-ideal
filtration, hence by unipotent upper triangular matrices on the algebra.
This includes characteristic three.
\end{proof}

\subsection{The reduction}

For the $b$ pencil entries take the single algebra
\[
 \mathcal{B}=\prod_{j=0}^{b-1}\bigl(K_j\otimes T_{5+2j}\bigr)
 \quad\text{over }\Z/N.
\]
Its rank is $r\,b(b+12)$. No labels, subrings, idempotents or generators are
named in the oracle input. Over $\F_p$, local factors from different $j$
cannot be exchanged, since their nilpotency indices $6+2j$ differ. At an
inert gate the residue field has degree $r$; its Frobenius group has odd
order. The coefficient field inside the local algebra is intrinsic (its
elements solve $z^{p^r}=z$), so the kernel of the induced action on it is an
automorphism group of the tag over that field and has odd order by
Lemma~\ref{lem:tag}. If every gate is inert at one prime, the whole
automorphism group of that fiber has odd order. An automorphism of
determinant $-1\bmod N$ would reduce to determinant $-1\bmod p$ there, which
is impossible. All moduli passed to the oracle are odd.

Conversely, at a prime power where some gate splits, exchange two copies of
its tag and fix all other factors. This transposes two free blocks of odd
rank, so its determinant is exactly $-1$ even modulo the prime power. If every
prime has a split gate, CRT combines these local swaps into the required
global automorphism. This gives the exact decision bit for emptiness of the
bucket, for arbitrary odd moduli including prime powers. It remains to recover
all factors and bound the work.

\begin{remark}
Replacing the tags by full matrix algebras of distinct odd sizes
$1,3,\dots,2b-1$ gives an associative version. Center-linear automorphisms of
each local matrix block are inner, with determinant one by cancellation of
left and right multiplication. Scalar field automorphisms and block
permutations have the same orientation behavior as above.
\end{remark}

\subsection{Public decoding and reconstruction}
\label{sec:anchor-decoder}

Given the bucket-emptiness oracle from the preceding subsection, we recover
every prime factor of $N$ in four deterministic steps.

\begin{enumerate}
\item \textbf{Separate hidden directions in each block.}
Fix an odd-degree block $r\mid t$ of width $d\ge1$. There are at most $L$
distinct hidden character rows $x\in\F_r^d$. Choose an anchor coordinate
$j$ and consider the normalized rows $v=x/x_j$ for which $x_j\ne0$. Choose a
finite extension $K/\F_r$ of the least positive degree $u$ satisfying
$|K|=r^u>\binom{L}{2}(d-1)$. Encode $v$ by the polynomial
$P_v(Z)=\sum_{i=0}^{d-1}v_iZ^i$. Two distinct normalized rows collide at at
most $d-1$ evaluation points, so some $a\in K$ separates every normalized
row at this anchor.

\item \textbf{Read isolated ratios via bucket queries.}
For each public pair $(a,z)\in K^2$, the condition $P_v(a)=z$ is equivalent,
on the nonzero-anchor bucket $x_j\ne0$, to
\[
 \sum_i x_i a^i-zx_j=0\quad\text{in }K.
\]
Expanding in a public $\F_r$-basis of $K$ gives $u$ homogeneous constraints
on $x$. The negation of the emptiness bit detects each possible ratio $v_i=c$
after adding the constraint $x_i-cx_j=0$ for each $i$ and $c\in\F_r$. Retain a
normalized row only if every ratio list is a singleton. Each such read is a
genuine occupied projective class, and a separating evaluation point ensures
that all classes with anchor $j$ are read. Enumerating every anchor,
evaluation point, and target, canonicalizing the resulting rows, and including
the zero candidate yields at most $L+1$ directions per block.

The field size is at most $r\max\{1,\binom{L}{2}(d-1)\}$, and $K$ can be
constructed by enumerating monic irreducible polynomials of degree $u$.
Each block requires at most $d^2|K|^2r$ oracle calls, each with $u+1$
constraints and at most $b=1+(u+1)(r-1)$ gates of table rank at most
$r b(b+12)$. Since all block widths and degrees are bounded by $t+2$, field
arithmetic, table preparation, and query scheduling use time polynomial in
$t$ and $L$ per block.

\item \textbf{Combine block directions into prime-square candidates.}
Choose one recovered direction $v_r$ in each odd block and the zero vector in
the degree-two block. For each shifted prime $\ell$, combine the relevant
entries of these directions by CRT into a logarithm $b_\ell$ modulo $\ell-1$,
which is squarefree, and form the common candidate $\beta\bmod S$ by CRT from
$g_\ell^{b_\ell}\bmod\ell$. For the directions belonging to a hidden prime
$p$, there is one scalar modulo each odd $r$ converting its direction into
the corresponding logarithm vector of $p^2$, while the logarithms of $p^2$ in
the degree-two block vanish. The scalar choices therefore combine into one
exponent $e\bmod t$ with $\beta^e\equiv p^2\pmod S$. Since $S>N^2$, the least
nonnegative residue is the integer $p^2$. Enumerating the $t$ exponents and
retaining exact squares yields proper divisors by integer square root and
$\gcd$.

\item \textbf{Bound the total work and recurse.}
Writing $\omega=\omega(t)$ for the number of prime divisors of the squarefree
exponent $t$, we have $\omega!\le t$, hence $\omega=O(\log L)$ from the APR
bound. At most $t(L+1)^\omega$ candidate powers are tested, with each modular
operation involving at most $O(t\log(t+1))$ bits in the public product $S$.
This is $\exp(O((\log L)^2))$ work. Direct divisor checks handle even and
conductor factors, and recursively splitting proper divisors has at most $L$
prime leaves. If no proper divisor is found, completeness of the decoder
certifies primality for $N>1$. These bounds, including explicit table
preparation, establish Theorem~\ref{thm:anchor}.
\end{enumerate}

\subsection{A pair that forces different witnesses at different primes}

Use cubic characters at conductors $7$ and $13$; the anchor is the first
coordinate and the mask is the second. There are two inputs, both $1$ modulo
$91$, whose columns of Frobenius translations on the three public period
tables are permutations of $(0,1,2)$ but whose answers differ: on one input
the three columns are distinct cyclic shifts, and on the other they are
constant. Even recording the complete unordered shift statistics separately
for every gate loses the answer. Dirichlet's theorem lets the primes vary in
the prescribed residue classes modulo $91$, giving infinitely many such
patterns.

Every witness of determinant $-1$ on the positive pattern yields all three
factors. For each gate the constructed algebra has a known block over the
input ring. These blocks are characteristic: this follows fiberwise from
nilpotency index and the uniqueness of idempotent lift over nilpotent ideals.
Compute the determinant on each block. For the matrix construction its
reduction at every prime is a sign. For the commutative construction raise
each block determinant to the odd exponent $H=\lcm_j(3(m_j-4))$, with
$m_j=5+2j$. On a residue fiber this kills the determinant of the internal tag
action by the cotangent calculation. The semilinear residue Frobenius, acting
on each copy of the field basis, has determinant one. What remains is the sign
of the permutation of split local copies. At each prime only one gate can give
a negative sign, and the product of the signs must be negative. Hence
$\gcd(N,1+\det_j^H)$ reads the prime assigned to that gate on these squarefree
inputs.

\subsection{Sharp limits on removing more structure}

Suppose the $h+1$ characters are independent and let $G=\F_r^{h+1}$. The
forbidden elements are exactly the nonzero vectors of the anchor axis $D$.

\begin{proposition}\label{prop:blocking}
One fixed polynomial tested for a root at every good-reduction prime needs
degree at least $r(1+h(r-1))$.
\end{proposition}

\begin{proof}
Take the compositum of its splitting field with the field defining $G$. A
Sylow $r$-subgroup of the compositum's Galois group surjects onto $G$. No root
stabilizer in that subgroup can project onto a nonzero element of $D$, by the
Frobenius fixed-point criterion and Chebotarev~\cite{Chebotarev}. The projected stabilizer of
one representative per orbit suffices since $G$ is abelian. Each lies in a
hyperplane $a=L(f)$ missing the punctured axis, and each orbit has length at
least $r$. To cover all good elements, the $L$'s must meet every affine
hyperplane in the dual $\F_r^h$. The affine blocking theorem of Jamison
and Brouwer--Schrijver~\cite{Jamison,Brouwer} gives the bound $1+h(r-1)$.
For completeness, translate the set to contain zero. The product
$\prod_{L\ne0}(1-L(f))$ is the delta
function at zero, and its unique reduced polynomial has degree $h(r-1)$. The
union of the coordinate axes in the dual attains equality. This proof permits
auxiliary nonabelian splitting fields.
\end{proof}

\begin{proposition}\label{prop:conjugacy}
Testing only conjugacy of permutations in two $G$-sets of the same size needs
at least $r^{h+1}$ points on each side.
\end{proposition}

\begin{proof}
The cycle type of an order-$r$ permutation is determined by its fixed-point
count. The difference of the permutation characters is therefore
$c\,1_{D\setminus0}$ for a nonzero integer $c$, since all nonzero powers of a
generator have the same fixed points. Pairing with a complex character
nontrivial on $D$ gives the integer $-c/|G|$. Thus $|G|\mid c$ and each side
has at least $|G|$ points. Equality is attained by the regular action and $r$
copies of $G/D$.
\end{proof}

\begin{proposition}\label{prop:etale}
A single fixed unmarked finite \'etale algebra with abelian splitting field
cannot detect the cubic predicate at $7$ and $13$ by an odd automorphism, at
any rank.
\end{proposition}

\begin{proof}
In the cyclotomic Galois group take the order-three unit supported at $7$. It
projects nontrivially onto the anchor and trivially onto the mask. In a
rejecting fiber its permutation must have distinct odd cycle lengths; a swap
of two equal cycles of odd length is odd, and an even cycle itself is odd.
Its order divides three, so there can be at most one fixed point and one
$3$-cycle. The entire geometric set therefore has at most four points. Combine
this element with the order-three unit supported at $13$. Their subgroup maps
isomorphically onto $C_3^2$ in the two characters, but its permutation image
on four points is cyclic of order at most three. Rejection at the first
element and acceptance at the identity would make the accepting set on this
subgroup a kernel. The complement of the punctured axis is not a subgroup.
Kronecker--Weber~\cite{Washington} includes every fixed auxiliary abelian number field in this
argument; Chebotarev~\cite{Chebotarev} realizes the signatures away from bad primes. The proof
allows neither input-adaptive choices of algebra nor extra incidence
relations.
\end{proof}

\section{Orientation oracles}\label{sec:orientation}

The orientation oracle tests for an isomorphism of determinant one in
specified bases. Its input promise is that the two underlying algebras
are isomorphic over the base ring. Let $N=pq$ with distinct odd primes and
let $L$ be its bit length.

\begin{theorem}\label{thm:orientation}
Splitting $N$ has a deterministic $L^{O(\log\log L)}$-time Turing reduction to
the following decision, with unit-cost oracle access. The inputs are
multiplication tables in specified ordered bases for two isomorphic finite
\'etale $\Z/N$-algebras. Is there a $\Z/N$-algebra isomorphism whose matrix
in those bases has determinant $1\bmod N$?
\end{theorem}

Every query has odd prime rank. For each comparison of two different fields,
both are inert at both primes. After public basis normalization, every
isomorphism in such a comparison has the same determinant, either $+1$ or
$-1$ modulo $N$. The constructor supplies neither isomorphisms nor prime
factors.

\subsection{The bit in the determinant}

In a degree-$r$ block of the APR reconstruction, write $x,y\in\F_r^d$ for the
discrete-log coordinates of $p,q$ at the public conductor primes. Their sum $w$
is computable from $N$. For any form $F$ with $F(w)=0$, the corresponding
cyclic algebra $A_F$ has Frobenius shifts $F(x),-F(x)$ at the two primes. Both
fibers split if the shift is zero, and both are fields otherwise. The integral
period construction works from the coefficients of $F$. Relative scalar
multiples matter here: normalizing each form independently as a projective
point would lose the slope.

Index the embeddings of each algebra cyclically by its generator. Changing the
origin translates them, an even permutation for odd $r$. When
$F(x),G(x)\ne0$, an intertwiner of their Frobenius actions must be affine on
the indices. Its multiplier is $G(x)/F(x)$ or the reciprocal according to the
direction of the map. Translation has positive sign, and multiplication by a
nonzero residue has sign equal to its Legendre symbol by Zolotarev's lemma~\cite{Zolotarev}.
Negating both shifts at $q$ gives the same answer. All local isomorphisms exist
and have the same sign at each prime. The two local isomorphisms combine by
CRT.

The orientation is a public scalar. In a period basis $e_j=\sigma^j(e_0)$, the
embedding matrix has rows $(\sigma^i e_j)_j$ after choosing one embedding. Its
determinant $\delta$ is fixed by cyclic shift and its square is the trace
discriminant. If $f$ is the product of the active conductor primes, that
discriminant is $f^{r-1}$: all $r-1$ nontrivial characters have conductor $f$.
For the split order take $f=1$. In the real embedding, reversing the row
indices gives a circulant with positive determinant: the constant eigenvalue
is $\sum e_j=1$ and the remaining eigenvalues occur in nonzero conjugate
pairs. Therefore
\[
 \delta=(-1)^{(r-1)/2}f^{(r-1)/2}.
\]
The public basis change with determinant $f^{-(r-1)/2}$ makes the oriented
volume identical across both tables. Negating that basis determinant gives the
opposite orientation. Neither operation requires a modular square root. The normalized basis keeps the sum of its basis elements equal to the
multiplicative identity $1$.

\subsection{Recovering the slope without breaking the promise}

\begin{enumerate}
\item \textbf{Identify zero coordinates.} Compare the normalized table $A_F$
with the oppositely oriented version of itself. At a split fiber there is a
transposition. At an inert fiber all automorphisms are powers of an odd-length
cycle. Hence a determinant-one map between these two bases exists exactly in
the split case. The unmarked identity is always available. Choose a nonzero
anchor $G(x)$ if there is one.
\item \textbf{Determine a nonzero ratio.} Start its possible slopes $S$ at
$\F_r^\times$. Choose $a\notin S$. Comparing the normalized tables for
$F-aG$ and $G$ returns YES exactly when $s-a$ is a square for the hidden
$s=F(x)/G(x)$. Both fields are inert at both primes on either answer. The
choice of shift makes this a promise about every query actually sent.
\item \textbf{Balance the two answers.} With $\chi$ the quadratic character,
$\chi(0)=0$, the sum over all $a$ of $(\sum_{s\in S}\chi(s-a))^2$ is
$|S|(r-|S|)$. The diagonal terms contribute $r-1$, and each off-diagonal
correlation is $-1$ by the fractional linear substitution
$(s-a)/(t-a)$. Hence some excluded $a$ has imbalance at most $\sqrt{|S|}$.
Find it by enumeration in time polynomial in the public numerical degree $r$.
A reply leaves at most $(|S|+\sqrt{|S|})/2$ candidates. This takes $O(\log r)$
comparisons including the final small sets. At $r=127$ the tested rule took
six or seven comparisons for every nonzero slope.
\item \textbf{Recover the factor.} Use the forms $X_i-w_iX_j/w_j$ when a
nonzero public pivot $w_j$ exists, and coordinate forms otherwise. Their ratios
give a vector $z$ with $x\in\langle z,w\rangle$. Enumerating the projective
possibilities $z+aw$ and the public direction when needed gives at most $r+2$
candidates per block, including zero. The block with no nonzero neutral
coordinate is covered by the public direction and zero. Each block uses at
most $d(1+3\lceil\log_2(r-1)\rceil)$ orientation calls. Since $r+2\le r^2$ for
odd $r$, the total number of direction tuples is at most $t^2$. The square
reconstruction of Section~\ref{sec:anchor-decoder}, including the $t$ possible
exponents, therefore tests at most $t^3$ candidate powers. The arithmetic,
period table construction and candidate enumeration are polynomial in $t$
and $L$, giving the claimed $L^{O(\log\log L)}$ work.
\end{enumerate}

\subsection{The graph interpretation and its limits}

On the $r$ embeddings, draw an arc $i\to j$ when $j-i$ is a nonzero square
modulo $r$. Over the residue ring this is a finite \'etale relation: take the
union of the graphs of the square powers of the successor, forgetting which
power gave each arc. For an inert comparison, Frobenius forces any possible
bijection to be affine. It preserves these arcs exactly when its multiplier is
square. For a split test compare the relation with its nonsquare analogue on
the same table. A nonsquare multiplier exchanges the two in a split fiber. In
an inert fiber only translations commute with the common Frobenius. At $r=5$
this construction compares two arithmetic pentagons
(Figure~\ref{fig:pentagon}). Geometrically both are
the same five-cycle on every input.

\begin{figure}[t]
  \centering
  \begin{tikzpicture}[
    font=\footnotesize,
    vtx/.style={circle, draw=black!70, fill=white, inner sep=1pt,
      minimum size=4.6mm, font=\scriptsize},
    sqarc/.style={PaperBlue, line width=1.1pt},
    nsarc/.style={black!30, densely dashed, line width=.7pt},
  ]
    % Left pentagon: square differences {1,4} highlighted
    \begin{scope}[shift={(-2.15,0)}]
      \foreach \k in {0,1,2,3,4} {
        \pgfmathsetmacro{\ang}{90 - 72*\k}
        \node[vtx] (L\k) at (\ang:1.08) {$\k$};
      }
      % Inner pentagram (nonsquares) behind
      \foreach \a/\b in {0/2,2/4,4/1,1/3,3/0} {
        \draw[nsarc] (L\a) -- (L\b);
      }
      % Outer pentagon (squares) in front
      \foreach \a/\b in {0/1,1/2,2/3,3/4,4/0} {
        \draw[sqarc] (L\a) -- (L\b);
      }
      \node[PaperBlue, font=\scriptsize\bfseries] at (0,1.58)
        {Square arcs $j-i\in\{1,4\}$};
      \node[black!70, font=\scriptsize, align=center] at (0,-1.52)
        {$s\in\{1,4\}$ preserves outer $C_5$\\[-1pt]$\bigl(\tfrac{s}{5}\bigr)=+1,\ \det=+1$};
    \end{scope}

    % Mapping arrow between the two pentagons
    \draw[line width=.9pt, PaperBlue, -{Stealth[length=2.2mm]}]
      (-0.72,0.12) -- (0.72,0.12)
      node[midway, above=2pt, font=\scriptsize\bfseries, PaperBlue] {$i\mapsto 2i$}
      node[midway, below=2pt, font=\scriptsize, black!70, align=center]
        {$(1\,2\,4\,3)$\\[-1pt]odd};

    % Right pentagon: image under i -> 2i (nonsquare differences {2,3} highlighted)
    \begin{scope}[shift={(2.15,0)}]
      \foreach \k in {0,1,2,3,4} {
        \pgfmathsetmacro{\ang}{90 - 72*\k}
        \node[vtx] (R\k) at (\ang:1.08) {$\k$};
      }
      % Outer pentagon (squares) dashed
      \foreach \a/\b in {0/1,1/2,2/3,3/4,4/0} {
        \draw[nsarc] (R\a) -- (R\b);
      }
      % Inner pentagram (image of square arcs under i -> 2i) in front
      \foreach \a/\b in {0/2,2/4,4/1,1/3,3/0} {
        \draw[sqarc] (R\a) -- (R\b);
      }
      \node[PaperBlue, font=\scriptsize\bfseries] at (0,1.58)
        {Nonsquare arcs $j-i\in\{2,3\}$};
      \node[black!70, font=\scriptsize, align=center] at (0,-1.52)
        {$s\in\{2,3\}$ swaps $C_5\leftrightarrow\text{star}$\\[-1pt]$\bigl(\tfrac{s}{5}\bigr)=-1,\ \det=-1$};
    \end{scope}
  \end{tikzpicture}
  \caption{The arithmetic pentagon at $r=5$. Both highlighted relations are
    geometrically a $5$-cycle on the embeddings $\Z/5\Z$. An affine Frobenius
    intertwiner $i\mapsto si+c$ preserves the square-difference cycle when
    $s\in\{1,4\}$ (even permutation, $\det=+1$) and maps it onto the
    nonsquare star when $s\in\{2,3\}$ (odd $4$-cycle, $\det=-1$), reflecting
    Zolotarev's lemma.}
  \label{fig:pentagon}
  \Description{Two regular pentagons on vertices 0 through 4 stand side by
    side. On the left, the outer five-cycle for square differences 1 and 4 is
    drawn in solid blue and the inner five-point star is dashed gray. An
    arrow labeled i maps to 2i and odd cycle (1 2 4 3) points to the right
    pentagon, where the inner star is solid blue and the outer five-cycle is
    dashed gray.}
\end{figure}

Two restricted bounds help identify the purpose of the orientation.

\begin{proposition}\label{prop:orientation-rank}
Let $E=C_r^2$. On nonzero slopes $s$, require two fixed ordinary $E$-sets of
the same rank to have isomorphic restrictions to the cyclic group on the slope
line exactly when $s$ is a square. The optimal common rank is
$r\lceil(r-1)/4\rceil$.
\end{proposition}

\begin{proof}
The difference in fixed-point counts on a line $H$ is $c+rd_H$, where $c$ is
the difference in singleton counts and $d_H$ the difference in numbers of
orbits with stabilizer $H$. Regular orbits add zero. Fixed-point counts
determine the restriction because remaining cycles have length $r$. If
$c\ne0$, every square line needs at least one orbit on the same side, costing
$r(r-1)/2$. If $c=0$, each nonsquare line needs an orbit on one side.
Distribute the nonsquare lines as evenly as possible across the two sets and
balance ranks with an excluded line if needed. This attains the lower bound.
\end{proof}

\begin{proposition}\label{prop:orientation-erase}
In the same orientation model, let the possible Frobenius elements belong to
an elementary abelian group $C_r^d$. If the rank of the algebra exceeds
$r+1$, then whenever two underlying fibers are isomorphic either orientation
is attainable, so every promised comparison of normalized orientations
answers YES. Consequently, at an informative nonzero fiber of rank greater
than one, Frobenius must act as a single $r$-cycle with at most one fixed
point, and any nontrivial transitive orbit of $C_r^d$ comes from a single
linear character.
\end{proposition}

\begin{proof}
At any element of $C_r^d$, every cycle has length $1$ or $r$. If the rank
exceeds $r+1$, there are at least two cycles of the same length. Exchanging
them is an odd permutation that commutes with Frobenius, so both
orientations are attainable whenever the underlying fibers are isomorphic.
For a nonzero fiber of rank greater than one to remain informative, there
can be at most one $r$-cycle and at most one fixed point; in those ranks,
any nontrivial transitive orbit of $C_r^d$ has stabilizer of index $r$ and
therefore arises from a single linear character.
\end{proof}

The bound requires the stated Frobenius group and allows no other marked
structure. It explains why a ratio of two Frobenius shifts is the natural
observation in one prime-degree block.

\subsection{Checks and arithmetic shortcuts}

With degree five and public conductors $11$ and $31$, the four moduli in
Table~\ref{tab:orientation-checks} are all $1$ modulo $341$ and every field
in the unshifted comparison is inert at both primes. The ordinary graph
constructor received only $N$ and the public residue classes. On the promise
$p<q<4p$, the only integer through $\lfloor\sqrt N\rfloor$ sharing a prime
with $N$ is $p$. The constructor uses the batched progression product over
the square-slope classes (described in Section~\ref{sec:joint-graph}), then
renders its nonunit test as two ordinary trees. As in
Section~\ref{sec:joint-graph}, the graph sizes count the output vertices and
the progression product belongs to the preparation cost; the rightmost column
of Table~\ref{tab:orientation-checks} shows the arithmetic shortcut in this
implementation.

\begin{table}[t]
\centering
\small
\setlength{\tabcolsep}{4pt}
\begin{tabular}{rrcrr}
\toprule
$N$ & Hidden slope & Ordinary \GI & Vertices/tree & $\gcd(P,N)$ \\
\midrule
$31{,}373$  & $4$ & YES & $182$ & $137$ \\
$40{,}921$  & $1$ & YES & $194$ & $151$ \\
$251{,}659$ & $2$ & NO  & $218$ & $1$   \\
$261{,}889$ & $3$ & NO  & $218$ & $1$   \\
\bottomrule
\end{tabular}
\caption{Degree-five orientation controls at conductors $11$ and $31$
($N\equiv1\pmod{341}$). The rightmost column records the $\gcd$ of the
prepared progression product $P$ with $N$.}
\label{tab:orientation-checks}
\end{table}

A separate verifier can take only the normalized tables and the public
primes. At an inert prime it computes the determinant of $(b_j^{p^i})$ inside
each algebra. It is a scalar because Frobenius cyclically permutes an odd
number of rows. Ordering the embeddings by true Frobenius shows that the ratio
of these two volumes gives the determinant of any field isomorphism.

Replacing the local exponent $p$ by $N$ cannot implement that verifier: at the
larger prime $q$, $x\mapsto x^N$ fails to fix all base scalars, since
$q-1\nmid p-1$. More generally any known integer exponent $e>1$ whose powering
fixes every scalar unit modulo $N$ supplies a multiple $e-1$ of
$\lcm(p-1,q-1)$, sufficient for randomized splitting by the usual
repeated-squaring argument. A graph compiler should therefore be tested for
whether it preserves the orientation bit at affordable cost even when it
supplies neither the prime nor such an exponent.

\section{Joint splitting at one hidden prime}\label{sec:joint}

Given an odd integer $N$ and two public cyclic cubic fields unramified at
every prime of $N$, ask whether some prime dividing $N$ splits completely in
both fields. For example, the two fixed fields of conductors $7$ and $13$ test
$p^2=1\bmod7$ and $p^4=1\bmod13$. We give an exact order-five symmetry
criterion. Section~\ref{sec:joint-graph} gives an ordinary graph construction
for this joint-splitting question under an additional input promise.

\subsection{An order-five automorphism detects joint splitting}

Let $A_1,A_2$ be the two cubic rings of integers reduced modulo $N$, in
integral bases. Form the direct product $C=A_1\times A_2$ of rank six over
$R=\Z/N$, leaving the two summands unmarked in the target. At any prime
$p\mid N$, permuting interchangeable factors and applying field automorphisms
within each factor yields the three local automorphism groups in
Table~\ref{tab:cubic-fibers}.

\begin{table}[t]
\centering
\small
\setlength{\tabcolsep}{4pt}
\begin{tabular}{lccc}
\toprule
Fibers at $p$ & Degrees & Group & Order\\
\midrule
Both split & $1^6$ & $S_6$ & $720$\\
One splits & $1^3\,3$ & $S_3\times C_3$ & $18$\\
Neither & $3^2$ & $(C_3\times C_3)\rtimes S_2$ & $18$\\
\bottomrule
\end{tabular}
\caption{Local automorphism groups of the unmarked rank-$6$ product
$C=A_1\times A_2$ at a prime $p\mid N$.}
\label{tab:cubic-fibers}
\end{table}

\paragraph{Order-five criterion.}
Reduction modulo $p$ preserves the automorphism group of a finite \'etale
algebra modulo $p^e$, and CRT multiplies the local orders since the base is
fixed. Thus if $s$ distinct primes divide $N$ and $k$ of them split in both
cubics, $|\Aut_R(C)|=18^{s-k}720^k$, whose $5$-adic valuation is exactly $k$.
By Cauchy's theorem, $k>0$ holds if and only if the global algebra $C$ admits
an automorphism of order five. Marking the two summands would lose the
five-cycle, which moves points between them.

The tensor product also works at rank nine. Its two local cycle types are nine
fixed points and three $3$-cycles. Only the former centralizer contains an
element of order seven. Rank six is minimal in the following narrower sense.

\begin{proposition}\label{prop:rank6}
For two independent cyclic cubic characters, a single permutation set for
their joint group $C_3^2$ must act faithfully to distinguish identity
Frobenius from every nonidentity by its local permutation type. The minimum
size of a faithful set in this model is six.
\end{proposition}

\begin{proof}
A set of size at most five has at most one orbit of size three, since two
disjoint orbits of size three would require six points. Any such orbit has a
kernel of order three. An action with only singleton orbits is trivial.
Two three-point actions with distinct kernels give a faithful action on six
points.
\end{proof}

\subsection{Why fixed root tests can miss the split prime}

A positive replacement for a single cubic splitting test uses the Eisenstein
extension. Assume $3$ and the conductor are units modulo $N$. Set
$S=R[w]/(w^2+w+1)$. In the public cyclic period basis $e_0,e_1,e_2$, form
$t=e_0+w^2e_1+we_2$. Cyclic shift acts on $t$ by $w$, so $z=t^3$ is a public
scalar in $S$. The vector $t$ generates the corresponding eigenline by
Fourier inversion in this basis. On each geometric split fiber a generator of
this eigenline is a unit, since its three coordinates are nonzero scalar
multiples of one another. The elements $1,t,t^2$ give the three eigenlines,
hence the base-changed cubic is $S[X]/(X^3-z)$. At a hidden prime the residue
degree introduced by $S$ is one or two and cannot turn an inert cubic into a
split cubic. Roots lift over prime powers. Therefore $z$ is a cube in $S$
precisely when the original cubic splits at every prime.

The same argument works in prime degree $r$ with a public cyclic normal basis
when $r$ is a unit: adjoin a primitive $r$-th root of unity, use the $r$-term
eigenvector, and take its $r$-th power. The base extension has rank $r-1$ and
every residue degree divides $r-1$, so it preserves nontrivial order-$r$
Frobenius.

\begin{proposition}\label{prop:menu}
Fix any finite menu of number-field root-existence tests and finite \'etale
algebra-isomorphism tests descended from characteristic zero, and any public
fixed modulus $m$. Consider decoders using only those global yes/no answers
and $N\bmod m$. There are balanced squarefree semiprimes with identical
observations and opposite answers to the joint cubic question, for any two
fixed independent cyclic cubics.
\end{proposition}

\begin{proof}
Take a finite Galois compositum of the two cubics, all the test splitting
fields, and the $m$-th cyclotomic field. Lift a nonzero vector in the joint
cubic quotient to an element of the Galois group. Raising it to the
prime-to-three part of its order gives an element $g$ of $3$-power order still
having nonzero cubic image. Compare prime Frobenius pairs $(1,g^2)$ and
$(g,g)$. Both have the same product on the cyclotomic quotient. In any
permutation representation, $g$ and $g^2$ generate the same group. They
therefore have the same orbits and fixed points. For a nonempty root set,
identity always fixes a root. For two finite sets, local isomorphism at $g$
implies equal cardinalities, which gives isomorphism at identity too. Hence
every global test has the same answer on both pairs. Only the first pair
contains a prime with zero joint cubic image. Chebotarev~\cite{Chebotarev} in proportional
windows realizes the prescribed conjugacy classes at distinct good primes,
with the two factors as close in ratio as desired. The argument permits
adaptive choices from the fixed menu. Input-dependent radicands, new fields,
counts of roots, and algorithms that inspect additional binary data lie
outside it.
\end{proof}

For the conductors $7$ and $13$, a concrete collision for the two-conductor
compositum itself is $547\cdot277=151{,}519$ against
$457\cdot821=375{,}197$. The prime residues modulo $91$ are $(1,4)$ and
$(2,2)$, and both products are $4$ modulo $91$. The first input has one
jointly split prime and the second has none. The order-five test
distinguishes them with group orders $12{,}960$ and $324$.

\subsection{A multiplication congruence as an integral lattice}

Write the public multiplication map of $C$ as a $6\times36$ matrix $M$. In
$\Z^{36}\oplus\Z^6$ take the lattice of pairs $(z,w)$ with $w=Mz\bmod N$. It
has the block basis with top row $(I_{36},0)$ and bottom row $(M,NI_6)$.
Restrict allowed changes of coordinates to $(U\otimes U,U)$ with
$U\in\mathrm{SL}_6(\Z)$. Preservation is exactly
$UM=M(U\otimes U)\bmod N$. An invertible multiplicative linear map
automatically preserves the unit. Require $U^5=I\bmod N$ and $U\ne I\bmod N$.
This gives one constant-dimensional integral description, constructible from
the two cubic tables in polynomial bit time.

For the forward implication choose one split prime component, permute five
scalar factors there, and use identity elsewhere. Its determinant is one on
every prime-power component. Surjectivity of
$\mathrm{SL}_6(\Z)\to\mathrm{SL}_6(R)$ lifts the resulting modular matrix.
Conversely any such modular action gives an algebra automorphism of order
five.

Requiring the integral lift itself to have order five loses mixed YES
instances. At any nonsplit component its reduction must be identity. For an
integral matrix of exact order five in dimension six the rational
characteristic polynomial must be $(X-1)^2\Phi_5(X)$, with trace $1$, whereas
the identity has trace $6$. At a nonsplit prime other than $5$ the traces
cannot agree. Thus the integral lift condition is strictly stronger than the
modular one, and the modular formulation is the correct one.

\subsection{Preparing an ordinary graph from public conductor classes}\label{sec:joint-graph}

For prime conductors $\ell_1,\ell_2\equiv1\pmod3$, set $m=2\ell_1\ell_2$.
Let $H$ be the subgroup of odd unit classes passing both cubic tests, and
$U=H\cup NH^{-1}\bmod m$. The constructor checks that the conductors are
distinct and $N$ is coprime to $m$. For distinct prime factors $p<q<4p$,
compute
\[
 P=\prod_{1\le d\le\lfloor\sqrt N\rfloor,\ d\bmod m\in U}d\pmod N.
\]
The only positive multiple of either prime in this interval is $p$.
Consequently $P$ is a nonunit modulo $N$ exactly when $p$ or $q$ belongs to
$H$. To render this nonunit decision as an ordinary graph comparison, compute
by continued fractions the two Farey fractions of denominator at most $N-1$
immediately bracketing $P/N$ (specifically, the first fraction at or above
$P/N-1/(4N^2)$ and the last at or below $P/N+1/(4N^2)$, with $0\le P<N$).
When $P$ is a nonunit, both endpoints equal the same reduced fraction; when
$P$ is a unit, they are the two Farey parents of $P/N$, whose denominators
sum to the odd integer $N$ and therefore differ in parity. Encoding the two
independent endpoint labels as two rooted trees yields trees that are
isomorphic exactly when $P$ is a nonunit. The constructors take the modulus
and the two conductors, with the factor-balance condition supplied as a
promise. A $\gcd$ with the prepared residue $P$ would already reveal $p$ on
every balanced YES input.

Put $T=\lfloor\sqrt N\rfloor$, $u_{\mathrm{cls}}=|U|$, and
$R_0=\lfloor T/m\rfloor$. All progressions have $R_0$ terms plus at most one
extra. A common baby polynomial $\prod_{0\le j<\beta}(X+jm)$ serves every
complete block of every class, and a second polynomial serves all
equal-length tails. With $\beta$ near $\sqrt{u_{\mathrm{cls}}R_0}$ capped at
$R_0$, monic multipoint evaluation costs
$\widetilde O((u_{\mathrm{cls}}+\sqrt{u_{\mathrm{cls}}R_0})\poly(\log N,\log m))$
bit operations after listing the classes. The implementation scans $m$
residues to obtain them, at an additional $O(m\poly(\log m,\log N))$ cost.
The output has $O(\log N)$ vertices per tree. For fixed conductors the
preparation estimate has fourth-root scale in the numeric modulus $N$, so the
stated upper bound is exponential in the input bit length $L$.

For an arbitrary composite, $\gcd(P,N)=1$ still certifies NO. A qualifying
prime at most $T$ would occur in the product. For a qualifying prime above
$T$, its complementary divisor is between $2$ and $T$ and belongs to
$NH^{-1}$. A nonunit product can now be an incidental hit. The general
implementation splits at a proper gcd and recurses. When the gcd equals the
entire modulus, binary search for the first nonunit prefix gives an individual
$d\le T$ with proper gcd. Prime leaves are tested directly. The product
returned by these calls is the full prime-power part supported on qualifying
primes.

\begin{remark}
Accelerating the numerical product would already factor. Take the three
independent cubic characters of conductors $7$, $13$, and $19$. Their joint
label is a vector in $\F_3^3$. The $13$ lines through the origin cover every
vector. Each line is the intersection of the kernels of two fixed independent
linear forms, so it describes simultaneous splitting in two fixed cubic fields
(their conductors may be composite). Apply the balanced product formula to the
preimage of each line in the same fixed conductor group. For the line
containing the smaller prime's vector, the product contains that prime, and no
other multiple of either prime occurs in its range. Thus a gcd of one of the
$13$ products recovers the smaller prime. This is a deterministic reduction
for every promised odd semiprime $p<q<4p$. It concerns computing the numerical
residues. A graph constructor preserving only their Boolean decisions could
avoid this extraction.
\end{remark}

\section{The minimum graph size for a prescribed linear action}\label{sec:geometry}

We prove Theorem~\ref{thm:minimum}. We first describe a construction for an
arbitrary odd prime power $q$, then prove the sharp lower bound for
$q\in\{3,5\}$. Write $q=p^e$ with $p$ prime. Let $V=\F_q^d$ with $d\ge2$,
let $X=V\setminus\{0\}$, and put $n=q^d-1$.
Consider the unital algebra $A=\F_q\oplus V$ with product
\[
 (a,x)(b,y)=(ab,ay+bx).
\]
The square-zero elements are precisely $0\oplus V$. A unital
$\F_q$-algebra automorphism fixes the scalars and preserves this subspace.
Conversely every invertible linear map of $V$ preserves the displayed
multiplication when extended by the identity on scalars, so the
$\F_q$-algebra automorphisms act on the nonzero square-zero elements as
$\GL(V)$ in its natural action. When field automorphisms of $\F_q$ are also
permitted, a field automorphism $\sigma\in\Aut(\F_q)$ combined with an
invertible additive map $T$ satisfying $T(ax)=\sigma(a)T(x)$
preserves the displayed multiplication with $\sigma$ acting on scalars. Thus
the natural symmetry group in this generality is the semilinear group
$\Gamma L(d,q)=\GL(d,q)\rtimes\operatorname{Gal}(\F_q/\F_p)$.

In the prescribed-action model of Section~\ref{sec:model}, we require a
graph $\Gamma$ containing $X$ as an invariant vertex set to satisfy
$\Aut(\Gamma)|_X=\GL(V)$ (or $\Gamma L(d,q)$), inducing the exact
specified permutations on the retained vertices $X$.

\subsection{A construction with vectors and linear forms}

Take disjoint copies of $X$ and of the set of nonzero linear forms
$Y=V^*\setminus\{0\}$. The bipartite evaluation incidence $f(x)=1$ is the
finite-field unimodular graph of Nica~\cite[Definition 1.3]{Nica}, also studied
through affine hyperplanes by Qiao, Du and Koolen~\cite[Section 4]{Qiao}.
Add the matching $\{x,-x\}$ on $X$ and join $x$ to
$f\in Y$ precisely when $f(x)=1$. Figure~\ref{fig:evaluation-example}
shows both kinds of edges in dimension two. There are no edges within $Y$.
For each vertex, the evaluation constraint selects an affine hyperplane of
$q^{d-1}$ neighbors in the other side. The matching adds one edge per vector,
so the degrees $q^{d-1}$ and $q^{d-1}+1$ distinguish the two sides.
Any two independent vectors have a common neighbor given by a form taking
value one on both. For two proportional vectors, choose a third vector
independent of them, which is possible because $d\ge2$. All vector vertices
therefore lie in one connected component, and each form has a vector neighbor.

The graph has $2n$ vertices and $nq^{d-1}+n/2$ edges. Its size is exponential
in the dimension. The theorem concerns the cost of retaining a particular set
of vertices explicitly.

\begin{figure}[t]
  \centering
  \begin{tikzpicture}[
    x=1cm, y=7.6mm, font=\footnotesize,
    vector/.style={draw=black!55, fill=white,
      minimum width=13.5mm, minimum height=5mm, inner sep=1pt},
    form/.style={draw=PaperBlue, circle, fill=PaperBlue!10,
      minimum size=7.8mm, inner sep=0pt, font=\small},
    evaluation/.style={PaperBlue, line width=.85pt},
    matching/.style={black!70, densely dashed, line width=.85pt},
    grp/.style={draw=black!18, fill=black!2},
  ]
    % Subtle level-set background frames
    \draw[draw=PaperBlue!25, fill=PaperBlue!4]
      (-2.12,-1.52) rectangle (-0.42,1.52);
    \draw[draw=PaperBlue!25, fill=PaperBlue!4]
      (0.42,-1.52) rectangle (2.12,1.52);
    \draw[grp]
      (-2.12,-2.95) rectangle (2.12,-1.92);

    % Level-set headers
    \node[PaperBlue, font=\scriptsize\bfseries] at (-1.27,1.88) {$f(x)=1$};
    \node[PaperBlue, font=\scriptsize\bfseries] at (1.27,1.88) {$f(x)=-1$};
    \node[black!60, font=\scriptsize] at (0,1.88) {$\{x,-x\}$};

    % Form vertices
    \node[form] (f) at (-3.35,0) {$f$};
    \node[form] (negf) at (3.35,0) {$-f$};
    \node[PaperBlue, font=\scriptsize, align=center] at (-3.35,-1.15)
      {form\\$f(a,b)=a$};
    \node[PaperBlue, font=\scriptsize, align=center] at (3.35,-1.15)
      {opposite\\form $-f$};

    % Non-kernel opposite pairs
    \foreach \row/\b/\negb in {1/-1/1,0/0/0,-1/1/-1} {
      \node[vector] (x\row) at (-1.27,\row) {$(1,\b)$};
      \node[vector] (negx\row) at (1.27,\row) {$(-1,\negb)$};
      \draw[evaluation] (f) -- (x\row.west);
      \draw[evaluation] (negx\row.east) -- (negf);
      \draw[matching] (x\row.east) -- (negx\row.west);
    }

    % Kernel opposite pair
    \node[vector] (u) at (-1.27,-2.42) {$(0,1)$};
    \node[vector] (negu) at (1.27,-2.42) {$(0,-1)$};
    \draw[matching] (u.east) -- (negu.west);
    \node[black!65, font=\scriptsize] at (0,-3.32)
      {$\ker f$: $f(x)=0$ (incident to neither $f$ nor $-f$)};

    % Compact legend
    \draw[evaluation] (-3.55,-4.15) -- (-2.95,-4.15);
    \node[anchor=west, font=\scriptsize] at (-2.90,-4.15)
      {evaluation edge $g(x)=1$};
    \draw[matching] (0.55,-4.15) -- (1.15,-4.15);
    \node[anchor=west, font=\scriptsize] at (1.20,-4.15)
      {matching $\{x,-x\}$};
  \end{tikzpicture}
  \caption{Slice of the $16$-vertex evaluation graph for $V=\F_3^2$ showing
    all eight vectors $X$ (rectangles) and two opposite forms $f,-f\in Y$
    (circles), where $f(a,b)=a$. Adjacency of a matched pair $\{x,-x\}$ to
    $f$ and $-f$ separates the three level sets $f(x)\in\{1,-1,0\}$. In the
    full graph, all eight forms appear so every vector has degree $3+1=4$
    and every form has degree $3$.}
  \label{fig:evaluation-example}
  \Description{Two opposite form circles f and -f on the left and right
    connect by three solid blue evaluation edges each to shaded boxes
    grouping the level sets f(x)=1 and f(x)=-1. Horizontal dashed matching
    edges pair opposite vectors across the two columns. A bottom shaded box
    labeled ker f contains the matched pair (0,1) and (0,-1) with no
    evaluation edges to f or -f. A two-item legend at the bottom labels the
    solid blue evaluation edges and dashed matching edges.}
\end{figure}

\subsection{Every graph automorphism is semilinear on the vector side}

Write $P$ and $Q$ for the induced permutations of $X$ and $Y$ in the
construction, and extend $P$ by $P(0)=0$. The matching gives
$P(-x)=-P(x)$. The evaluation edges give, for every nonzero $x$ and every
nonzero $f$,
\[
 f(x)=1 \iff Q(f)(P(x))=1.
\tag{1}
\]
We first show that $P$ carries affine hyperplanes to affine hyperplanes.
Every affine hyperplane avoiding $0$ has the form
$H_h=\{x\in V:h(x)=1\}$ for a unique nonzero linear form $h$: writing such a
hyperplane as $\{x:g(x)=c\}$ with $c\ne0$, take $h=c^{-1}g$. By (1) and the
bijectivity of $P$ and $Q$,
\[
 P(H_h)=H_{Q(h)}.
\tag{2}
\]
Thus $P$ maps affine hyperplanes avoiding the origin onto affine hyperplanes
avoiding the origin.

Next, $P$ maps hyperplanes through the origin to hyperplanes through the
origin. Fix a nonzero linear form $f$. The $q-1$ level sets
\[
 L_c=\{x:f(x)=c\},\qquad c\in\F_q^\times,
\]
are pairwise disjoint affine hyperplanes avoiding $0$, and
$L_c=H_{c^{-1}f}$. By (2) their images are pairwise disjoint affine
hyperplanes avoiding $0$. Two affine hyperplanes in dimension $d\ge2$ that
are disjoint are parallel, because non-parallel hyperplanes have direction
spaces summing to $V$ and therefore intersect. Hence the $q-1$ images are
parallel. They are the $q-1$ nonzero cosets of their common direction, whose
remaining coset is a hyperplane through $0$. Since $P$ is a bijection of $V$
fixing $0$, the image of $L_0=\{f=0\}$ is that remaining coset:
$P(\{f=0\})=\{g=0\}$ for some nonzero linear form $g$. Thus $P$ maps every
affine hyperplane to an affine hyperplane.

Consequently $P$ preserves affine lines and affine planes. An affine
$k$-dimensional space is an intersection of $d-k$ affine hyperplanes.
By bijectivity,
\[
 P(H_1\cap\cdots\cap H_{d-k})=P(H_1)\cap\cdots\cap P(H_{d-k}).
\]
The right-hand side is an affine space with $q^k$ elements, hence has
dimension $k$. For $k=d$ the intersection is all of $V$. In particular $P$
preserves parallelism, since distinct parallel lines are disjoint and coplanar.

We use the following direct argument for semilinearity in this setting
(cf.\ the fundamental theorem of affine geometry~\cite{Scherk}).
For independent $x,y$, the lines through $0$ spanned by $x$ and $y$ map
to distinct lines through $0$, so $P(x),P(y)$ are independent. The point
$x+y$ is the intersection of $x+\F_q y$ and $y+\F_q x$. Parallelism
gives $P(x+y)=P(x)+P(y)$. If $x,y$ are nonzero and proportional with
$x+y\ne0$, take $z$ independent of $x$. Expanding $P(x+y+z)$ using
$(x+y)+z$ and $x+(y+z)$ gives the same additivity identity. The cases
$x+y=0$ and a zero summand follow from $P(-x)=-P(x)$ and $P(0)=0$.

For each nonzero $x$, write $P(ax)=\sigma_x(a)P(x)$ for the induced
bijection $\sigma_x$ of $\F_q$, which fixes $0$ and $1$. For independent
$x,y$, expand $P(a(x+y))=P(ax)+P(ay)$ in the independent vectors
$P(x),P(y)$. This gives $\sigma_x=\sigma_y=\sigma_{x+y}$. For two
proportional vectors compare both to a vector independent of them. Thus
all $\sigma_x$ equal one map $\sigma$. Applying $P$ to $(a+b)x$ and
$a(bx)$ shows that $\sigma$ respects addition and multiplication.
Therefore $\sigma$ is a field automorphism and
\[
 P(a x+b y)=\sigma(a)P(x)+\sigma(b)P(y).
\tag{3}
\]
For nonzero $f$, the map $x\mapsto \sigma^{-1}(Q(f)(P(x)))$ is
$\F_q$-linear and, by (1), has the same one-level set as $f$. Two linear
forms with the same one-level set have the same kernel, given by differences
of points on that set, and agree at every point on it. Hence
\[
 Q(f)(P(x))=\sigma(f(x)),\qquad x\in V,\ f\in Y.
\tag{4}
\]
Conversely, for any invertible $\sigma$-semilinear $P$, the formula
$Q(f)=\sigma\circ f\circ P^{-1}$ permutes the nonzero linear forms.
The pair preserves the matching since $P(-x)=-P(x)$ and the evaluation
edges since $\sigma(1)=1$. Therefore
\[
 \Aut(\Gamma)|_X=\Gamma L(d,q)=\GL(d,q)\rtimes\Aut(\F_q),
\]
and (4) makes the extension of each $P$ unique. For $q=p^e$ with $e>1$
the field automorphisms contribute a nontrivial semilinear part. For prime
$q$ the field automorphism group is trivial and $\Aut(\Gamma)|_X=\GL(V)$.

\begin{proposition}\label{prop:construction}
For every odd prime power $q$ and $d\ge2$, the evaluation graph on $X\cup Y$
above is connected, has $2(q^d-1)$ vertices, and satisfies
$\Aut(\Gamma)|_X=\Gamma L(d,q)$. When $q$ is prime, this is
$\Aut(\Gamma)|_X=\GL(d,q)$.
\end{proposition}

We now turn to the lower bound and restrict to $q\in\{3,5\}$; both are prime,
so $\Gamma L(d,q)=\GL(d,q)$.

\subsection{A lower bound on the auxiliary vertices}

Let $U$ be the set of $k$ vertices outside $X$ in a graph satisfying the
hypotheses of Theorem~\ref{thm:minimum}. Write $C$ for the binary adjacency
matrix from $X$ to $U$. For each $x\in X$ define
\[
 D_x=C_{x,*}-C_{-x,*}.
\]
Thus $D_{-x}=-D_x$. The real matrix $D$ takes one row $D_x$ from each opposite
pair $\{x,-x\}$, for a total of $n/2$ rows. For $q=3$ the $\GL(V)$-orbits
on unordered pairs of distinct nonzero vectors are the opposite pairs and
the independent pairs.
For $q=5$ there is one further orbit, the pairs $\{x,\pm2x\}$; this class is
stable under negation because $2^{-1}=-2=3$ in $\F_5$. Hence in both cases
the transposition $\tau_x$ interchanging $x$ and $-x$ and fixing every other
vector preserves every edge inside $X$ in any $\GL(V)$-invariant graph.

\begin{lemma}\label{lem:nonzero}
No row of the signed adjacency matrix $D$ vanishes.
\end{lemma}

\begin{proof}
Let $\tau=\tau_x$ interchange $x$ and $-x$ and fix every other vector. By the
orbit discussion above it preserves every edge within $X$. If $D_x=0$, then
$x$ and $-x$ have identical neighbors in $U$, so extending $\tau$ by the
identity on $U$ preserves every edge. It fixes $y$ and $x+y$ for any $y$
independent of $x$, yet moves their difference $x$. This contradicts
linearity.
\end{proof}

\begin{lemma}\label{lem:orthogonal}
The rows of $D$ are pairwise orthogonal over $\R$.
\end{lemma}

\begin{proof}
Let $x,y$ be distinct representatives. If $x,y$ are independent, a linear map
negates $x$ and fixes $y$. An extension to a graph automorphism permutes the
columns of $D$ and takes the row for $x$ to its negative while fixing the row
for $y$. Thus their real inner product equals its negative and is zero.

For $q=5$ there remains the case that $x,y$ are dependent, so after replacing
$y$ by $-y$ (which negates $D_y$) we may assume $y=2x$. Let $\varphi$ be a
graph automorphism whose restriction to $X$ is the scalar map $2I$, and let
$T$ be the permutation operator on $\R^U$ induced by $\varphi$ on $U$. Then
$D_{2x}=T D_x$. Since $(2I)^2=-I$, the restriction of $\varphi^2$ is $-I$,
hence $T^2D_x=D_{-x}=-D_x$. As $T$ is an orthogonal permutation matrix,
$T^{-1}D_x=-TD_x$. Therefore
\[
 \begin{aligned}
 \langle D_x,D_{2x}\rangle
 &=\langle D_x,TD_x\rangle
 =\langle T^{-1}D_x,D_x\rangle\\
 &=-\langle TD_x,D_x\rangle
 =-\langle D_x,TD_x\rangle,
 \end{aligned}
\]
so $\langle D_x,D_{2x}\rangle=0$; the case $y=-2x$ follows by replacing $y$
with $-y$.
\end{proof}

\begin{lemma}\label{lem:opposite}
The nonzero columns of $D$ can be paired with their negatives, so $k\ge n$.
\end{lemma}

\begin{proof}
A lift of $-I$ permutes the auxiliary columns, taking $D$ to $-D$. Every
nonzero column occurs with the same multiplicity as its negative. Each pair
contributes at most one independent direction. By Lemmas~\ref{lem:nonzero}
and~\ref{lem:orthogonal}, the $n/2$ rows of $D$ are nonzero and pairwise
orthogonal, so $\rank D=n/2$. Consequently $n/2=\rank D\le k/2$, proving
$k\ge n$.
\end{proof}

This completes the proof of Theorem~\ref{thm:minimum}. The lower bound holds
for disconnected graphs and for arbitrary kernels of restriction; the
construction is connected and has unique extensions.

\begin{remark}\label{rem:even}
The hypothesis that $q$ is odd is essential to this argument. In characteristic
two, $-I=I$, so the opposite-pair matching degenerates and the lift of $-I$
used in Lemma~\ref{lem:opposite} is trivial. The bound $2(q^d-1)$ is not
asserted for even $q$; for example, when $q=2$ and $d=2$ the complete graph on
the three nonzero vectors already realizes $\GL(2,2)\cong S_3$.
\end{remark}

\subsection{The equality case}

If $k=n$, equality in the rank bound requires that all columns belong to
nonzero opposite pairs. Taking one column from each pair
gives a square matrix $W$ with entries in $\{0,1,-1\}$ and
$2WW^{\mathsf T}=DD^{\mathsf T}$. Transitivity of $\GL(V)$ on the opposite
pairs makes all row norms equal. Thus $WW^{\mathsf T}=wI$ for a positive
integer $w$, the defining identity of a weighing matrix. In the evaluation
graph each row $D_x$ takes the value $1$ at the $q^{d-1}$ forms with
$f(x)=1$ and $-1$ at the $q^{d-1}$ forms with $f(x)=-1$. Thus the weighing
matrix from the construction has weight $w=q^{d-1}$.

\subsection{Equal orders, different automorphism groups}

In dimension three over $\F_3$, an invertible linear transformation is
determined by an ordered basis. The three successive choices give
$26\cdot24\cdot18=11{,}232$ maps. Restricting attention to permutations of a
single basis keeps just six. A more interesting discrepancy appears after
passing to projective space.

The projective plane over $\F_3$ has $13$ points and $13$ lines. Its incidence
graph loses the distinction between $x$ and $-x$. The natural linear action
has kernel $\{I,-I\}$, since a transformation fixing every direction is
scalar. To see the last assertion, apply the map to basis vectors and then to
their pairwise sums. By the fundamental theorem of projective
geometry~\cite{Gill}, the type-preserving group has order $11{,}232/2=5{,}616$.
There is no nonidentity automorphism of the prime field.

Orthogonal complement with respect to the coordinate pairing interchanges
points and lines while preserving incidence. Because the bipartite graph is
connected, any automorphism either preserves both sides or exchanges them. The
order doubles back to $11{,}232$. Losing the central sign and admitting a
duality have cancelled numerically.

The projective graph group has trivial center. Fix a point $p$. Its stabilizer
among collineations has point orbits of sizes $1$ and $12$, since
representatives of two distinct directions extend to a vector basis. A central
automorphism must send $p$ to a vertex fixed by this stabilizer. No line
qualifies, since its four points would form a union of those orbits. The only
possibility is $p$ itself. All points are thus fixed, and each line is
determined by its points. In contrast, $-I$ is central and nonidentity in
$\GL(3,3)$.

For general odd $q=p^e$ and $d\ge3$, the point--hyperplane incidence graph
of $\mathrm{PG}(d-1,q)$ has automorphism group
$\mathrm{P\Gamma L}(d,q)\rtimes C_2$, where the $C_2$ is duality. Its order is
$2e|\GL(d,q)|/(q-1)$, whereas the evaluation graph has order
$e|\GL(d,q)|$. Thus these two graph groups have equal order precisely at
$q=3$. The point-stabilizer argument for the trivial center of the incidence
group also applies in general. For prime $q$ the evaluation graph group is
$\GL(d,q)$, whose center consists of the $q-1$ nonzero scalar matrices.

\section{How many split tests must be observed at the same prime?}\label{sec:threshold}

Let $r$ be an odd prime and let the independent character values at each hidden
prime be a row $(a,f_1,\dots,f_h)$ over $\F_r$, with $h\ge1$. The original
menu has the anchor $a$ and the $h(r-1)$ gates $a-cf_i$ for $c\ne0$. A gate
splits when its value is zero. The desired YES means absence of a row with
$a\ne0$ and $f=0$, equivalently absence of a row with no split gate. Each
observation below is a histogram over distinct primes. No prime names or
cross-query row labels are provided.

\begin{theorem}\label{thm:threshold}
From all joint Boolean split counts on at most $h$ gates one can reconstruct
the entire multiset of split patterns whenever the number $s$ of hidden primes
is strictly below
\[
 s_*=2^{h-1}\bigl(1+(r-1)^h\bigr).
\]
At $s_*$ there are realizable opposite answers even with identical counts and
identical public conductor residue. For any larger size, append the same
passing rows on both sides. For arbitrary size, arity $h+1$ suffices.
\end{theorem}

\begin{proof}
Consider a signed integer difference between two candidate split histograms
with the same observations. On the split-anchor slice $a=0$ a coordinate group
is either entirely split or entirely inert. This gives a binary word in $h$
positions. On the other slice each coordinate group has either no split or one
named color $c$. This gives a word in $r$ symbols in each of the $h$
positions. These are exactly the $2^h+r^h$ possible signatures under
independence.

On the binary slice, the anchor and at most $h-1$ additional gates give all
proper-coordinate marginals. Their signed differences vanish. Summing over one
coordinate therefore switches a sign, so the signed entries are proportional
to the alternating cube. The same proper-coordinate marginals on the other
slice vanish after subtraction, including the zero symbol by taking
complements.

Now choose one named color in each coordinate group. The observed $h$-fold
intersection includes exactly its specified color word on the nonzero-anchor
slice and the all-split word on the binary slice. Thus every fully colored
word has the same signed multiplicity $C$. Successively summing over a
coordinate forces a word with $z$ zero symbols to have multiplicity
$C(1-r)^z$. The binary all-split entry is $-C$. Conversely these two signed
arrays cancel in every intersection of at most $h$ gates. Indeed a proper
subset of coordinate groups leaves a zero marginal on each slice; using all
groups requires exactly one color per group and their contributions cancel.
Intersections involving the anchor are already proper on the binary slice.
Joint histograms of arbitrary zero/one patterns follow by inclusion--exclusion.

This proves the integer kernel has a single generator, obtained at $C=1$
(illustrated for $h=1,r=3$ in Figure~\ref{fig:threshold-kernel}). The
full absolute mass is $2^h+[2(r-1)]^h$. Half lies on each sign, so a nonzero
difference needs at least $s_*$ primes on each side. The forbidden word has
signed multiplicity $(1-r)^h$, hence precisely one side of this primitive
example has any forbidden prime. One additional intersection, the anchor and
one fixed color from each group, reads the missing binary all-split
multiplicity. This proves sufficiency at $h+1$.
\end{proof}

\begin{figure}[t]
  \centering
  \begin{tikzpicture}[
    font=\footnotesize,
    cell/.style={draw=black!50, fill=white,
      minimum width=16.5mm, minimum height=9.8mm, align=center, inner sep=1pt},
    forb/.style={draw=PaperBlue, line width=1pt, fill=PaperBlue!12,
      minimum width=17.5mm, minimum height=9.8mm,
      align=center, inner sep=1pt},
    slice/.style={draw=black!22, fill=black!2},
  ]
    % Left box: Binary slice (a = 0), x in [-5.35, -1.25], center -3.30
    \draw[slice] (-5.35,-0.95) rectangle (-1.25,1.30);
    \node[font=\scriptsize\bfseries, black!75] at (-3.30,0.98)
      {Binary slice ($a=0$)};
    \node[cell] (b0) at (-4.25,-0.12)
      {\scriptsize all-split\\[-1pt]\textbf{$-1$}};
    \node[cell] (b1) at (-2.35,-0.12)
      {\scriptsize inert\\[-1pt]\textcolor{PaperBlue}{\textbf{$+1$}}};

    % Right box: Nonzero-anchor slice (a != 0), x in [-0.75, 5.35], center 2.30
    \draw[slice] (-0.75,-0.95) rectangle (5.35,1.30);
    \node[font=\scriptsize\bfseries, black!75] at (2.30,0.98)
      {Nonzero-anchor slice ($a\ne 0$)};
    \node[cell] (c1) at (0.35,-0.12)
      {\scriptsize $c=1$\\[-1pt]\textcolor{PaperBlue}{\textbf{$+1$}}};
    \node[cell] (c2) at (2.25,-0.12)
      {\scriptsize $c=2$\\[-1pt]\textcolor{PaperBlue}{\textbf{$+1$}}};
    \node[forb] (cf) at (4.20,-0.12)
      {\scriptsize\textcolor{PaperBlue}{forbidden}\\[-1pt]\textbf{$-2$}};

    % Top anchor marginal check (centered directly above Binary slice)
    \draw[black!55, line width=.7pt]
      (-4.25,1.38) -- (-4.25,1.56)
      -- node[midway, above=2pt, font=\scriptsize, black!70]
        {anchor $a=0$: $(-1)+(+1)=0$}
      (-2.35,1.56) -- (-2.35,1.38);

    % Gate cancellation brackets underneath (clear of frame borders)
    \draw[PaperBlue, line width=.85pt]
      (b0.south) -- (b0.south |- 0,-1.32)
      -- node[midway, below=1.5pt, font=\scriptsize, PaperBlue]
        {gate $c=1$: $(-1)+(+1)=0$}
      (c1.south |- 0,-1.32) -- (c1.south);
    \draw[black!55, densely dashed, line width=.8pt]
      ([xshift=-2.5mm]b0.south) -- ([xshift=-2.5mm]b0.south |- 0,-1.96)
      -- node[midway, below=1.5pt, font=\scriptsize, black!65]
        {gate $c=2$: $(-1)+(+1)=0$}
      (c2.south |- 0,-1.96) -- (c2.south);

    % Summary strip (aligned symmetrically with [-5.35, 5.35])
    \node[draw=PaperBlue!30, fill=PaperBlue!4,
      anchor=north, align=center, font=\scriptsize, inner sep=4.5pt]
      at (0,-2.58)
      {\textbf{Split by sign ($s_*=3$ primes each):}\;
       YES ($+$): $3$ passing, $0$ forbidden \quad vs.\quad
       NO ($-$): $1$ passing, $2$ forbidden.\\[2pt]
       Every arity-$1$ gate count equals $1$ on both sides;
       the joint query $(a=0\wedge c=1)$ separates $0$ vs.\ $1$.};
  \end{tikzpicture}
  \caption{The primitive signed kernel ($C=1$) in the proof of
    Theorem~\ref{thm:threshold} for $h=1$ and $r=3$, on the $2^1+3^1=5$
    split signatures. Positive weights form a $3$-prime YES multiset and
    negative weights form a $3$-prime NO multiset with identical arity-$1$
    gate counts.}
  \label{fig:threshold-kernel}
  \Description{Two shaded boxes side by side show the five split signatures
    for h=1 and r=3. The left binary slice has weights minus one on all-split
    and plus one on inert. The right nonzero-anchor slice has weights plus
    one on colors c=1 and c=2 and minus two on the highlighted forbidden
    cell. Connecting lines show that the anchor sum and both color-gate sums
    all cancel to zero, while a summary box notes that positive and negative
    weights each total 3 primes and are separated by the joint query a=0 and
    c=1.}
\end{figure}

The decoder enumerates that one missing count between zero and $s$,
reconstructs the binary slice by inclusion--exclusion, then recovers the other
slice by subtracting named colors in each coordinate. It retains the
nonnegative results. The input uses $r^h+2^h-1$ intersection counts. Work is
polynomial in $s,r^h,3^h,h$; the APR block-size bounds of
Section~\ref{sec:anchor-decoder} keep these powers within the quasipolynomial
budget. Possible bad counts are spaced by $(r-1)^h$ when more than one
solution survives. Two compatible histograms differing by $k$ primitive moves
need at least $|k|s_*$ rows each. When the histogram is unique, it determines
the global emptiness decision directly without recovering the individual
prime identities.

The extremal examples can also have equal sums of character rows. For $h\ge2$,
use $a=1$ for each nonzero-anchor row, choose the $f_i$ to realize its colors,
and on the zero-anchor slice realize the two choices with $f_i=0,1$. Each
coordinate sum of the signed difference vanishes by summing over an unused
coordinate. For $h=1$, start with weight $1$ on $(1,t)$ for all $t\ne0$ and
weight $1-r$ at $(1,0)$. Move $(1,1)$ to $(2,2)$ and one negative copy of
$(1,0)$ to $(2,0)$. On the other slice put weight $+1$ at $(0,-1)$ and $-1$ at
$(0,0)$. The signed coordinate sum is zero. In either construction equal sums
allow the two products of conductor residues to be matched by adjusting one
lift by an element of the character kernel. Dirichlet's theorem supplies
distinct primes in the prescribed unit classes, including in a common
proportional interval far enough out. The two integers remain different, and
the obstruction is only to the specified observations.

\subsection{When full shifts or new directions are available}

For unrestricted row multiplicities the exact arity for the joint full shift
histograms of the same menu is $\max(2,h)$. To see the upper bound, a histogram
of $k$ linear observations supplies every Fourier coefficient on their linear
span. A frequency using a single mask coordinate may need the corresponding
gate and the anchor. For $k\ge2$ nonzero mask coordinates, take one gate from
each of their groups. The anchor-frequency contribution of each can be chosen
as any nonzero field element by varying its color and coefficient; any target
is a sum of $k$ nonzero elements for odd $r$. This covers every frequency and
hence recovers the row histogram. For the lower bound choose a frequency $w$
with zero anchor part and every mask coefficient nonzero. It lies outside the
span of fewer than $h$ gates; for $h=1$ it is also outside every single gate.
The hyperplanes $w\cdot x=0$ and $w\cdot x=1$ then have identical projected
histograms on the insufficient menus. Only the first contains forbidden rows.

\paragraph{Radon inversion with new linear forms.}
Opening up the menu to other linear forms changes the answer again. Let
$C_\ell$ count primes at which $\ell=0$, and let $N_{\mathrm{bad}}$ count
primes with $a\ne0$ and $f=0$. The Radon formula gives
\[
 r^h N_{\mathrm{bad}}=s+(r-1)\sum_{[v]\in\mathbb P^{h-1}(\F_r)} C_{v\cdot f}
            -\sum_{v\in\F_r^h} C_{a+v\cdot f}.
\]
Indeed each row with $f\ne0$ contributes zero after summing over $v$; a row
with $f=0$ contributes $r^h$ exactly when $a\ne0$. Single-gate counts along
new directions can therefore recover the answer even where the original menu
fails. Obtaining such counts directly from the coefficient data is the
unresolved step.

\section{A nonabelian lift of the factoring query}\label{sec:heisenberg}

The APR query has a row $(a,f)\in\F_r\times\F_r^h$ at each unknown prime
dividing $N$, where $r$ is an odd prime. It accepts if every row satisfies
$a=0$ or $f\ne0$. For two independent cubic masks, one affine witness space
with abelian translations needs at least $27$ geometric points. We constructed
two degree-nine number fields with one marked automorphism of order three
apiece whose equivariant isomorphism modulo $N$ decides the query.

\subsection{Where the representation size comes from}

The lower bounds apply to one fixed comparison realizing the predicate for
every character row, and, in the auxiliary case, for every lift of a row. For
number fields used uniformly at all good primes, Chebotarev~\cite{Chebotarev} supplies the
lifts. The bounds permit input-dependent comparisons, adaptive families and
ordinary graphs using other encodings to behave differently.

Write $G=D\oplus H$, where $D=\F_r$ is the anchor line and $H=\F_r^h$ is the
mask space. An exact local comparison accepts every group element except
$D\setminus\{0\}$. Consider two homomorphisms $\alpha,\beta:G\to A$ to a
finite symmetry group such that $\alpha(g)$ and $\beta(g)$ are conjugate in
$A$ precisely on the accepting elements. This models twists of the same
geometric graph with automorphism group $A$.

\begin{theorem}\label{thm:heisenberg}
Some irreducible complex representation distinguishing an anchor has degree at
least $r^h$. Consequently $|A|>r^{2h}$.
\end{theorem}

\begin{proof}
Select an irreducible character $\chi$ separating the two nonconjugate images
of an anchor. The virtual character $\delta=\chi\circ\alpha-\chi\circ\beta$
is nonzero and supported on the punctured anchor line. Tensoring with any
inflated character of $H$ leaves $\delta$ unchanged. The $r^h$ twists of each
constituent of $G$ are distinct. Any positive constituent of $\delta$
therefore forces all $r^h$ into $\chi\circ\alpha$. This also gives
$|A|>r^{2h}$ by the sum of squared irreducible degrees.
\end{proof}

The bound is attained using the standard Heisenberg representation
\cite{GurevichHadani}. Take the Heisenberg group on $(s,t,c)$, with
$s,t\in\F_r^h$ and central scalar $c$. On functions indexed by $u\in\F_r^h$,
the two compared operators multiply by $\zeta_r^{f\cdot u+a}$ and
$\zeta_r^{f\cdot u}$. Add translations of $u$ to get the full irreducible
representation: the diagonal weights are distinct and the translations are
transitive. A translation conjugates the operators exactly when
$f\cdot u=a$ is solvable. At $f=0$ the two operators are scalar. Their traces
differ exactly on the punctured anchor line.

For comparison, consider a compact graph consisting of $b=1+h(r-1)$ directed
$r$-cycles (one per pencil gate) whose allowed symmetry group is
$(C_r)^b\rtimes E$, where $E$ reverses any even subset of cycles. The least
degree of an irreducible distinguishing the reversal on a rejecting anchor is
$2^{b-1}$. Indeed every irreducible restricts on the normal rotation
subgroup to a single orbit of weights with a common multiplicity. If a weight
has a zero coordinate, an extra reversal at that coordinate makes the twisted
and original traces agree. Full-support weights have trivial stabilizer in
$E$; induction gives degree $2^{b-1}$. For such a weight $\lambda$, the trace
difference on shifts $s_j$ is
$\prod_j(\zeta_r^{\lambda_js_j}-\zeta_r^{-\lambda_js_j})$. It is nonzero
exactly when all gates are inert.

\begin{theorem}\label{thm:universal}
For an arbitrary auxiliary finite group $\Gamma$ surjecting onto $G$, the
sharp universal degree bound is $r^{\lceil h/2\rceil}$.
\end{theorem}

\begin{proof}
Require the conjugacy answer on every lift. Restrict to a Sylow $r$-subgroup
$P$ of $\Gamma$, still surjecting onto $G$. Choose a lift of a forbidden
element and a separating $\chi$. The nonzero character difference on $P$ is
invariant under all twists by $H^*$. If a positive irreducible constituent
$\theta$ has degree $r^j$, its twist stabilizer has size at most $r^{2j}$:
each stabilizing linear character occurs in $\theta\otimes\theta^*$. The
positive orbit contributes dimension at least $r^{h-j}$ and also at least
$r^j$. This proves the bound. If the auxiliary group is abelian, the
constituents are one-dimensional and the stronger $r^h$ bound survives.
\end{proof}

For sharpness put $m=\lceil h/2\rceil$ and embed $H$ linearly in the
$2m$-dimensional quotient of an exponent-$r$ Heisenberg group $E$ by its
center $\langle z\rangle$. Use as auxiliary group the preimage of $H$ times
the independent anchor $C_r$. Compare $x$ with $xz^a$. All central translates
of a noncentral $x$ are conjugate by nondegeneracy of the commutator form.
Distinct central powers are never conjugate. The usual $r^m$-dimensional
representation distinguishes them.

\subsection{Why a single affine witness space cannot match that degree}

Suppose a finite abelian group $T$ acts freely and transitively on the
geometric witnesses, and $G$ acts on them by affine maps. For an anchor
generator $d$, pass to the quotient $T'=T/(\rho(d)-1)T$ of the translation
group. Here $d$ acts by a nonzero translation $t$ of order $r$, since it had
no fixed point. Commutativity makes $t$ invariant. For $f\ne0$, both $f$ and
$f+d$ have fixed points; subtracting their fixed-point equations gives
$t\in(\rho(f)-1)T'$. Thus $H$ acts freely on all characters of $T'$ taking
$t$ to a specified primitive $r$-th root. There are $|T'|/r$ of them, so
$r^{h+1}$ divides $|T|$. The shear $(u,w)\mapsto(u,w+a+f\cdot u)$ attains
equality.

This divisibility still holds for an abelian translation group with arbitrary
auxiliary $\Gamma$. Restrict to $P$ as above and keep the $r$-primary part
$T_r$; the coprime affine part always has a fixed point for an $r$-power-order
element by averaging. On the translation set $T_r$ and its torsor take orbits
under the kernel of $P\to G$. The difference of their resulting permutation
characters on $G$ equals the average of the differences of fixed-point counts
over each coset of the kernel. It is zero on good elements, because a fixed
point identifies the two fixed sets, and strictly positive on bad elements.
Nonzero elements of $D$ have the same fixed counts on $G$-sets. Pairing the
difference with a character nontrivial on $D$ shows that this positive value
is divisible by $|G|$. It is at most $|T_r|$, an $r$-power. This proves the
divisibility.

\subsection{Which mask characters admit the lift over the rationals?}

\paragraph{Koch linking equations.}
Let the distinct public conductor primes $\ell_i\ne r$ be $1\bmod r$. Mask
vectors give $h$ independent characters on their cyclotomic compositum. For
each $\ell_i$ let $I_i$ be the vector of coefficients at that conductor and
$F_i$ the mask values of $\ell_i$ using the other conductors. The omitted
same-conductor Frobenius coordinate can be changed by inertia without
changing the following test. An alternating $h\times h$ matrix $\Omega$ gives
an exponent-$r$, class-two central lift unramified outside these conductors
when
\[
 I_i^{\mathsf T}\Omega F_i=0\qquad\text{for all }i.
\]
Koch's relation~\cite{Koch} for each tame inertia generator consists, modulo
the third lower $r$-central term, of its $(\ell_i-1)$st power and the product
of its commutators with the other generators raised to their linking numbers.
The power vanishes, and the commutators give the displayed linear equation up
to a common sign convention for the discrete logs. Conversely these checks
suffice for the assignments to respect the presentation in the class-two
exponent-$r$ target. For two single-conductor characters a nonzero form
exists exactly when the two conductor primes are mutual $r$th-power residues.

\paragraph{Maximal commutator order.}
The corresponding global statement can be made precise on all $n$ individual
conductor coordinates. Let $M$ be the maximal finite Galois extension of
$\Q$ of nilpotency class at most two and exponent dividing $r$, unramified
outside the distinct conductor primes, and let $\Lambda$ be the linear map
from alternating forms on $\F_r^n$ to the $n$ conductor linking equations.
Then
\[
 |[\operatorname{Gal}(M/\Q),\operatorname{Gal}(M/\Q)]|
 =r^{\binom n2-\rank\Lambda}.
\]
The global existence step was checked in Lean using finite-place Brauer
localization and a central twist removing ramification at $r$. Pulling a
form back along the public linear mask map gives the stated
weighted linking equations, including overlaps among conductor supports.

\paragraph{Rank bound from matchings and Pfaffians.}
If $\Omega$ has rank $2v$, its space embeds isometrically in a nondegenerate
alternating space of dimension $2(h-v)$: add a dual partner for each radical
vector. Use the preceding construction with $m=h-v$. The anchor acts by the
additional central twist, using its public cyclic character. At a hidden prime
the answer is independent of the choice of central lift.

For $h$ independent single-conductor masks at distinct primes, there are only
$h$ linear constraints on $\binom h2$ unknown entries. For $h\ge4$ there is
always an admissible $\Omega$ of corank at most two for even $h$, and at most
one for odd $h$. Take a basis of the solution space in echelon form with
upper-triangle columns in decreasing colexicographic order. Its pivots form a
graph on $h$ vertices missing at most $h$ edges. The Erd\H{o}s--Gallai~\cite{ErdosGallai}
extremal matching bound gives a matching of size at least
$\lfloor(h-1)/2\rfloor$. Meshulam's Pfaffian argument~\cite{Meshulam} then
gives rank at least twice the matching size among the zero/one sums of its
pivot matrices. On the matched vertices the Pfaffian has a nonzero squarefree
coefficient for their product and total degree the matching size. Enumeration
takes $2^{O(h)}$ times polynomial work. Thus a marked set of size at most
$r^{\lfloor h/2\rfloor+2}$ exists in this family.

At $r=3$ the pair $7,13$ fails and $7,181$ passes. More strikingly, none of the
six pairs among $7,13,19,37$ passes individually. Nevertheless the matrix with
upper entries $(2,1,1,2,1,0)$ in lexicographic pair order has nonzero
determinant modulo three and solves all four equations. It gives $m=2$ and a
$27$-point marked comparison in place of the universal $243$-point abelian
affine witness space.

\subsection{An explicit pair of nonic fields}

The construction is explicit. Start with the real cubic of conductor $7$ and
its ray class group modulo $181$ in the exponent-three quotient, which is
$C_3^2$. From an index-three subgroup one obtains a degree-nine field $F$ over
$\Q$ whose Galois closure is nonabelian of order $27$ and exponent three, with
field discriminant $7^6 181^4$. One defining polynomial is
\[
 x^9+x^8-34x^7+3x^6+350x^5-330x^4-729x^3+718x^2+356x-344.
\]
The center acts on $F$ by a rational order-three substitution $\sigma$. In the
index-nine action the point stabilizer is a noncentral line, so the central
action is nontrivial and generates the field automorphism group. Take the
cubic $y^3-y^2-4y-1$ of conductor $13$ with $\tau(y)=-1/(1+y)$. In the
compositum use $\delta=\sum_{j=0}^2\sigma^j(x)\tau^j(y)$. Its powers span a
field of degree nine fixed by the diagonal $\sigma\tau$, and $\sigma$ restricts
to its marked successor. Restriction changes the original central character by
the conductor-$13$ character up to sign. The sign choice leaves the predicate
unchanged.

The same construction with masks at $7$ and $223$ and anchor at $79$ gives a
second family. The three predecessor integers $6,222,78$ have squarefree least
common multiple $2{,}886$, so all three conductors are eligible in one APR
degree-three block. Twisting by the conductor-$79$ cubic $y^3-7y^2-10y-1$
gives the second marked table. At $13$ its two unmarked algebras have equal
splitting type, with opposite nontrivial marked Frobenius shifts.

\section{Obstructions}\label{sec:obstructions}

Each result below specifies the hypotheses on the construction, compiler,
or code representation to which its bound applies.

\subsection{Monomial bases and finite descent}

We use the standard cyclic-algebra presentation and inner-form descent
\cite{GilleSzamuely}. Let $K/\Q$ be totally real, cyclic of odd prime degree $r$, with normal basis
$e_i=\sigma^i e_0$ summing to $1$. Display the cyclic algebra
$D=(K,\sigma,c)$, $c>0$, in the basis $e_iu^j$.

\begin{proposition}\label{prop:monomial}
A rational multiplication-reversing map monomial in this basis exists exactly
when $c$ is an $r$-th power in $\Q$.
\end{proposition}

\begin{proof}
The support of the unit forces a monomial reversal to preserve the degree-zero
space $K$. Its restriction is some $\sigma^a$. Reversing $uk=\sigma(k)u$ shows
that the image of $u$ has only degree $-1$, so it is $wu^{-1}$ with
$\Norm(w)=c^2$. The images of $e_iu$ are obtained by multiplying a permutation
of the normal basis by $w/c$ in the degree $r-1$ space. For multiplication by
$v\in K^\times$ to be monomial, some positive power must be diagonal in the
basis. Thus $v^me_0=qe_0$ for $q\in\Q^\times$, giving $v^m\in\Q$. Every real
conjugate differs from $v$ by at most a sign. The odd Galois group acts
trivially on that sign, hence $v\in\Q$. Taking $v=w/c$ gives $w^r=c^2$,
forcing $c$ to be a rational $r$-th power. Conversely, for $c=s^r$, fix $K$ and
send $u$ to $s^2u^{-1}$. This is a monomial reversing involution.
\end{proof}

\begin{proposition}\label{prop:descent}
Suppose a proposed construction assigns a finite graph with Galois descent
data to the algebra, commutes with extension of the base field, and induces an
algebraic action of algebra automorphisms on its geometric vertices. Every
inner form of $M_r$ then gives the same descended graph as $M_r$.
\end{proposition}

\begin{proof}
Over an algebraic closure, changing a trivialization acts through
$\mathrm{PGL}_r$. The invertible matrices form a nonempty open subset of
affine matrix space and are connected in the Zariski topology. Their image
in $\mathrm{PGL}_r$ is connected as well. Any algebraic orbit map to a finite
discrete vertex set is therefore constant. For the complex case used in the
Lean development, one can also see path-connectedness explicitly. Given
invertible matrices $A,B$, the polynomial $\det(A+z(B-A))$ is nonzero at
$z=0,1$ and has finitely many roots. A path in $\C$ from zero to one avoiding
those roots gives a path of invertible matrices. Each continuous orbit map
on these representatives is constant, and every projective element has a
representative. Consequently multiplication of the vertex descent maps by
an inner twisting cocycle leaves those maps and the descended edges unchanged.
\end{proof}

This already applies over center $\Q$. It excludes a class of
basis-independent constructions at \emph{every} graph size. An algorithm using
the integral order, distinguished generators, or arithmetic of the input
digits falls outside these hypotheses.

Even a pointwise mark on $K$ leaves the finite-descent obstruction in force.
Fix $K,\sigma$ over $\Q$ and vary $c$. Over an algebraic closure $K$ becomes
the diagonal algebra with $r$ factors. The presentations for $c$ and $1$ become
isomorphic fixing it pointwise by sending $u_c$ to $hu_1$ with
$\prod_ih_i=c$. Automorphisms fixing the diagonal pointwise are diagonal
conjugations modulo scalar matrices, a connected torus. Thus all the marked
twisting cocycles again act trivially on a functorial finite vertex set. Naming
even the entire commutative field and the cyclic action does not by itself
supply a geometric finite graph that distinguishes the two answers.

\subsection{Compilers with opaque arithmetic inputs}

Jager and Schwenk~\cite{Jager} show that generic-ring algorithms for
quadratic residuosity or Jacobi-symbol computation yield factoring
algorithms. Here we quantify the leakage from the compiler's own
equality comparisons in a graph-decision pipeline.

Fix $N=pq$ with distinct odd primes and allow the compiler arbitrary public
constants depending on $N$.
The input $D$ is an opaque residue. The compiler can use addition, subtraction,
multiplication and equality on residues in $R$. Its graph output is a function
only of its public data, random seed and equality answers. In particular no
representative, opaque handle or bit of a $D$-dependent residue is passed to
the graph decider as a label. The decider may be arbitrary, and it acts after
the compiler produces the graphs.

\begin{theorem}\label{thm:opaque}
Suppose the final answer distinguishes the promised sign pairs $(+,+)$ and
$(-,-)$, with error probabilities $\eps_+,\eps_-$ on uniform inputs of the two
types. A simulator holding actual representatives can check $\gcd(x-y,N)$ at
each proposed equality $x=y$. On a uniform unit $D$ and the compiler's usual
randomness, this yields a proper factor with probability at least
\[
 \tfrac{1}{2}(1-\eps_+-\eps_-).
\]
\end{theorem}

\begin{proof}
Choose one uniform unit of each square sign at $p$, independently of one
uniform unit of each sign at $q$. Form the four CRT inputs from these choices
and fix the same joint random seed for their four executions. If the two
diagonal inputs are correctly classified, their decider outputs differ. Their
compilation traces must therefore have encountered a difference in an equality
answer. Follow the four executions along the common path up to the first
comparison for which the two local equality flags at $p$ and the two flags at
$q$ are not all the same. Along the common path, the actual residues under $p$
depend only on the input at $p$, and similarly at $q$, since the arithmetic
operations are componentwise and the branch history is shared. The four local
flags thus assign two bits to the row choices and two to the column choices.
Every nonconstant cut of $K_{2,2}$ has at least two edges, so at least two CRT
inputs give a mismatch of local equality flags (Figure~\ref{fig:opaque-cut}).
Those runs produce a proper gcd at that comparison. The diagonal answers are
both correct with probability at least $1-\eps_+-\eps_-$. Averaging the number
of leaks over the four inputs proves the bound.
\end{proof}

\begin{figure}[t]
  \centering
  \begin{tikzpicture}[
    font=\footnotesize,
    ok/.style={draw=black!40, fill=black!3,
      minimum width=19.5mm, minimum height=11mm, align=center, inner sep=2pt},
    leak/.style={draw=PaperBlue, line width=1pt, fill=PaperBlue!12,
      minimum width=19.5mm, minimum height=11mm,
      align=center, inner sep=2pt},
    kv/.style={circle, draw=black!65, fill=white, minimum size=6.2mm,
      inner sep=0pt, font=\scriptsize},
  ]
    % Left: 2x2 CRT input grid
    \begin{scope}[shift={(-1.75,0)}]
      \node[font=\scriptsize\bfseries, black!75] at (0,1.65)
        {Four CRT inputs (signs at $p,q$)};
      % Column headers (q)
      \node[font=\scriptsize, black!70] at (-1.05,1.06)
        {$q{=}+$\;($b_q^+{=}1$)};
      \node[font=\scriptsize, black!70] at (1.05,1.06)
        {$q{=}-$\;($b_q^-{=}0$)};
      % Row headers (p)
      \node[font=\scriptsize, black!70, anchor=east, align=right]
        at (-2.12,0.28) {$p{=}+$\\[1pt]($b_p^+{=}1$)};
      \node[font=\scriptsize, black!70, anchor=east, align=right]
        at (-2.12,-0.96) {$p{=}-$\\[1pt]($b_p^-{=}0$)};

      % Grid cells
      \node[ok]   at (-1.05, 0.28) {\scriptsize $(+,+)$\\[1pt]$(1,1)$ eq.};
      \node[leak] at ( 1.05, 0.28) {\scriptsize $(+,-)$\\[1pt]\textcolor{PaperBlue}{\textbf{$(1,0)$ leak}}};
      \node[leak] at (-1.05,-0.96) {\scriptsize $(-,+)$\\[1pt]\textcolor{PaperBlue}{\textbf{$(0,1)$ leak}}};
      \node[ok]   at ( 1.05,-0.96) {\scriptsize $(-,-)$\\[1pt]$(0,0)$ neq.};
    \end{scope}

    % Right: K_{2,2} bipartite cut view
    \begin{scope}[shift={(2.55,0)}]
      \node[font=\scriptsize\bfseries, black!75] at (0,1.65)
        {Induced $K_{2,2}$ cut};
      \node[kv, fill=PaperBlue!12, draw=PaperBlue] (p1) at (-0.85, 0.34) {$p^+$};
      \node[kv]                                    (p0) at (-0.85,-0.86) {$p^-$};
      \node[kv, fill=PaperBlue!12, draw=PaperBlue] (q1) at ( 0.85, 0.34) {$q^+$};
      \node[kv]                                    (q0) at ( 0.85,-0.86) {$q^-$};
      % Flag labels
      \node[font=\scriptsize, PaperBlue, left=2.5pt]  at (p1.west) {$1$};
      \node[font=\scriptsize, black!65, left=2.5pt]   at (p0.west) {$0$};
      \node[font=\scriptsize, PaperBlue, right=2.5pt] at (q1.east) {$1$};
      \node[font=\scriptsize, black!65, right=2.5pt]  at (q0.east) {$0$};
      % Non-cut edges
      \draw[black!35, densely dashed, line width=.75pt] (p1) -- (q1);
      \draw[black!35, densely dashed, line width=.75pt] (p0) -- (q0);
      % Cut (leak) edges
      \draw[PaperBlue, line width=1.15pt] (p1) -- (q0);
      \draw[PaperBlue, line width=1.15pt] (p0) -- (q1);
      \node[font=\scriptsize, PaperBlue, align=center] at (0,-1.58)
        {$\ge 2$ cut edges\\[1pt]at least $2/4$ $\gcd$ leaks};
    \end{scope}
  \end{tikzpicture}
  \caption{The $K_{2,2}$ cut argument in Theorem~\ref{thm:opaque} at the
    first equality test $x=y$ whose local flags $(b_p^+,b_p^-,b_q^+,b_q^-)$
    are not all identical (shown for the balanced assignment $(1,0,1,0)$).
    Every nonconstant $2$-coloring of $K_{2,2}$ crosses at least two edges
    (solid blue), each corresponding to a CRT input where $x-y$ vanishes
    modulo exactly one prime and $\gcd(x-y,N)$ reveals a proper factor.}
  \label{fig:opaque-cut}
  \Description{On the left, a two-by-two grid of CRT inputs indexed by local
    quadratic signs at p and q shows matching local flags on the diagonal
    cells (+,+) and (-,-), and highlighted blue leak cells on the
    off-diagonal cells (+,-) and (-,+). On the right, the bipartite graph
    K_2,2 connects vertices p plus, p minus to q plus, q minus with two
    dashed same-flag edges and two solid blue cut edges representing proper
    gcd leaks.}
\end{figure}

The simulator can hardwire the Jacobi-symbol $+1$ promise as a fixed input to the
compiler and run it on all units using the public time bound for the promised
inputs. This still gives $1/2$ in the exact case and constant success when both
errors are at most $1/2-c$ for a fixed $c>0$. It uses gcd computations during
compilation and never needs the final decider. This conclusion concerns
compilers without intermediate feedback from that decider.

For sharpness take $N=77$ and compile one of two fixed graphs according to
$D^{15}=1\pmod{77}$. The power has the local square signs as its residues at
$7$ and $11$. The equality is true on $(+,+)$, false on $(-,-)$ without a
proper gcd, and gives a proper gcd exactly on mixed signs. An algorithm that
chooses this exact comparison with probability $1-2\eps$ and otherwise chooses
a fair constant answer attains the bound with equal errors $\eps$.

\subsection{Modular codes}

The projector reduction of Bardet, Otmani and Saeed-Taha~\cite{Projector}
concerns permutation equivalence of codes with trivial hull over a field.
Here we study scalar witnesses in a marked modular code.

Let $R=\Z/N$ for odd $N>1$. A public marked code consists of a free direct
summand $C\subset R^r$ given by a generator matrix and a surjective linear
coordinate $\lambda:C\to R$. Let $D=\ker\lambda$. A signed coordinate
permutation $S$ qualifies when it maps $C_X$ to $C_Y$ and
$\lambda_YS=s\lambda_X$ on $C_X$. For a single object a \emph{mixed sign} is
such a multiplier with $s^2=1$ and $s\ne\pm1\bmod N$. A gcd then recovers a
proper factor.

\begin{proposition}\label{prop:sparse}
Let $L=\lceil\log_2(N+1)\rceil$. Suppose one of the source check spaces
$C_X$ or $C_X^\perp$ has a supplied sparse spanning set, with at most $m$
supplied vectors of weight at most $w$ in total across the two inputs. In
$\poly(L,r,m)(2r)^{O(w)}$ time one can return a candidate list containing
every authentic multiplier, or return a proper factor. The bound is
independent of the code's distance and hull dimension.
\end{proposition}

\begin{proof}
Enumerate all signed placements of the supplied sparse entry-magnitude
templates among the $r$ coordinates, keeping every vector that belongs to the
chosen module ($C_X$ or $C_X^\perp$, and similarly on the target), and form
the centered integer matrix $A$ whose columns are these accepted auxiliary
vectors. Create two oriented sites $(i,\pm1)$ for each primary and auxiliary
index; the total number of signed sites is $M\le 2(r+m(2r)^w)$. If $N\le M$,
enumerating all residues modulo $N$ already meets the bound. Otherwise, run
trial division up to $M$ (splitting $N$ if a small prime divides it) so all
primes of $N$ exceed $M$.

Color ordered pairs of signed sites by endpoint type, equality, twin status,
and signed matrix entries of $A$, and apply two-dimensional Weisfeiler--Leman
refinement~\cite{DawarVagnozzi} to obtain stable $0$--$1$ relation matrices
$A_t$ (the basis of a coherent configuration). Letting $|R_t|$ denote the
number of ones in $A_t$ (a product of integers at most $M$, hence invertible
modulo $N$), set $A_t^*=A_t^\top/|R_t|$ and define the linear averaging
operator $L(Z)=\sum_t A_t Z A_t^*$. Every $L(Z)$ commutes with the coherent
configuration algebra, and in particular with the signed matrix $A$, its
transpose, and the type and orientation operators. Modulo $N$, these
operators therefore preserve $\operatorname{im}A=C$ (or $\ker A^\top=C$ in
the dual-check case). On each complex block of the coherent algebra, $L(I)$
acts as a rational scalar with numerator and denominator at most $M$, so
$L(I)$ is invertible modulo $N$.

Since $\lambda L(I)$ is surjective and $\sum_x E_{xx}=I$ for the diagonal
matrix units $E_{xx}$ on signed sites, evaluating $\lambda_X L_X(E_{xx})z$ on
a basis vector $z$ at some source site $x$ produces either a unit $a\in R^\times$
or a proper divisor of $N$ via $\gcd$. Fixing that $(x,z)$ and trying every
target site $y$ of matching diagonal color via the corresponding cross-side
average yields a candidate multiplier $t_y/a$ per site $y$. For any
authentic signed transporter $S$, choosing $y=Sx$ recovers the exact
multiplier $s$, so the list of at most $M$ candidates (which may include
spurious units) contains every authentic multiplier.
\end{proof}

There is a symmetric consequence for the flag $D\subset C$. On $D^\perp$,
write $y^\top|_C=\mu(y)\lambda$. The coordinate $\mu$ is well-defined and
surjective with kernel $C^\perp$, since the original embedding splits. Signed
permutations preserve the dot product, so the multiplier on this dual flag is
$s^{-1}$. Thus a sparse spanning set for any one of $C,C^\perp,D,D^\perp$
suffices by applying Proposition~\ref{prop:sparse} to the appropriate flag.
For a one-logical-coordinate Calderbank--Shor--Steane (CSS) construction with
public low-weight checks, increasing the logical distances alone cannot move
the scalar recovery into \GI.

Two further tests do not require sparse checks. Over each residue field
$\F_p$, the two CSS logical distances of the flag $D\subset C$ are the
minimum weights of $v\in C_p$ with $\lambda_p(v)\ne0$ and of $y\in D_p^\perp$
with $\mu_p(y)\ne0$. If either logical distance is at most $t$ at even one
unknown prime, exhaustive support search yields a divisor or a list covering
all genuine multipliers in $(2r)^{O(t)}\poly(L,r)$ time. And even when both
logical distances are large, $h$ public punctures suffice if $h$ is the
common dimension of the hull $C\cap C^\perp$.

\paragraph{Self-dual codes and isotropic extensions.}
Finally, over any odd field, every orthogonal map preserving a self-dual code
$C\subset\F^r$ (of dimension $k=r/2$) has determinant $+1$. Indeed the
quotient of the ambient space by $C$ is canonically $C^*$ via the pairing. If
the map acts by $A$ on $C$, it acts by $A^{-\top}$ on the quotient, so the
determinants cancel. More generally, for two self-dual codes $C_X,C_Y\subset\F^r$
of dimension $k=r/2$, the determinant of any orthogonal map taking $C_X$ to
$C_Y$ is $(-1)^{k-\dim(C_X\cap C_Y)}$. To see this, complete a basis of the
intersection to a hyperbolic basis adapted to the two maximal isotropic
spaces. The $k-\dim(C_X\cap C_Y)$ noncommon basis vectors on each side pair
perfectly with those on the other side. Exchanging the two members of each
such pair is one transporter of the indicated determinant, and every other
transporter differs by a stabilizer. This is the determinant criterion
underlying the two-component decomposition of the maximal orthogonal
Grassmannian (see~\cite{Kresch} for the geometric setting). With unknown
$p,q$, modular rank elimination on the two bases computes the intersection
dimension in both fields or finds a proper $\gcd$.

This also rules out encoding the factor by swapping the two isotropic
extensions of $D$ at just one prime. Over each field, $D^\perp/D$ is a split
plane. Its two isotropic lines give exactly two maximal isotropic extensions
of $D$. A signed permutation preserving $D$ and taking $C$ to the other
extension locally has determinant $-1$ there, by the intersection formula.
Keeping the extension gives determinant $+1$. The determinant of a global
signed permutation is the same integer sign at both odd primes. It can swap
both choices or keep both. This restriction concerns the choice of extension;
a mixed scalar acting \emph{within} a fixed extension remains possible over
$\Z/N$ when the local actions at $p$ and $q$ are chosen independently.

\section{Scope of the Lean verification}\label{sec:formalization}

We checked formal versions of the 22 labeled results using Lean
4.36.0~\cite{Lean4} and Mathlib~\cite{Mathlib}. We used Tau Ceti and Nyll
for prime distribution, Chebotarev, class field theory and Kronecker--Weber
\cite{TauCetiLean,NyllLean}. The geometric checks include the evaluation-graph
construction and the $q=5$ rank argument, including the scalar-$2I$
orthogonality step, for $d\ge2$. The finite-descent formalization treats
continuous orbit maps over $\C$. The arithmetic permutation tests are
formalized through finite Galois actions and realized Frobenius classes.

The arithmetic reduction formalizations assume correct answers to queries
given by explicit multiplication tables. They prove decoder correctness,
square reconstruction, and numerical bounds for the exponent search,
number of queries, table ranks and candidate lists. For the analytic APR
input, the primary project derives its uniform progression estimate from
nonvanishing of nonprincipal Dirichlet $L$-functions in $\Re s>1/2$. The
proof uses standard analytic number theory methods (see
Montgomery and Vaughan~\cite{MontgomeryVaughan}) with explicit formalized
logarithmic-derivative bounds, Perron contour shift and truncation
estimates, followed by character orthogonality. It obtains
$\sum_{\ell\le x,\ \ell\equiv a\pmod m}\log\ell$ within one percent of
$x/\varphi(m)$ uniformly for coprime $a,m$ and $m<x^{1/16}$, where the
sum runs over primes and $x$ is sufficiently large. The supplementary
Lean 4.37.0 verification uses the community formalization of Dirichlet
GRH~\cite{DirichletGRHLean} to discharge the zero-free hypothesis.
The resulting declarations prove complete factoring and semiprime splitting
with their respective correct oracles and a uniform public exponent bound.
The reduction's bit-time accounting in Sections~\ref{sec:anchor} and
\ref{sec:orientation} is the mathematical analysis of those finite
algorithms and their explicit work bounds. A machine-level bit-cost semantics
for the underlying arithmetic routines is outside the Lean model.

The axiom audits covered 73 declarations for the primary verification and
6 for the supplementary verification. Each audited declaration depends only
on a subset of Lean's standard axioms \texttt{propext},
\texttt{Classical.choice} and \texttt{Quot.sound}.

\section{Conclusion}\label{sec:conclusion}

The complete-factoring reduction (Theorem~\ref{thm:anchor}) runs in
deterministic quasipolynomial time with unit-cost access to the oracle for
automorphisms of determinant $-1$. The semiprime reduction
(Theorem~\ref{thm:orientation}) uses an oracle for determinant-one
comparisons of promised-isomorphic \'etale algebras and achieves the sharper
oracle time bound $L^{O(\log\log L)}$. Both bounds include query preparation
and answer processing. For joint cubic splitting, an order-five symmetry on
an unmarked rank-$6$ product detects whether at least one prime dividing $N$
splits in both cubic fields (Section~\ref{sec:joint}).

For prescribed actions, the exact minimum is $2(q^d-1)$ vertices for
$\GL(d,q)$ with $q\in\{3,5\}$ (Theorem~\ref{thm:minimum}), and the same
evaluation-graph construction realizes $\Gamma L(d,q)$ for every odd prime
power $q$ (Proposition~\ref{prop:construction}). The minimum measures the
cost of retaining the full permutation action on the original vertices, even
when restriction from the graph automorphism group has an arbitrary kernel.

For the fixed menu of Boolean split tests, joint histograms of arity at most
$h$ determine the multiset of patterns below $2^{h-1}(1+(r-1)^h)$ distinct
primes (Theorem~\ref{thm:threshold}); ambiguity arises at the threshold, and
arity $h+1$ suffices for every size. In the fixed conjugacy comparison model,
the sharp irreducible degrees are $r^h$ for abelian auxiliary groups
(Theorem~\ref{thm:heisenberg}) and $r^{\lceil h/2\rceil}$ for arbitrary
auxiliary groups (Theorem~\ref{thm:universal}).

The monomial and finite-descent obstructions (Propositions~\ref{prop:monomial}
and~\ref{prop:descent}) apply to the specified basis and descent models. The
opaque-compiler bound (Theorem~\ref{thm:opaque}) concerns equality-only
compilation under its stated sign promise. Supplied sparse checks allow the
modular-code procedure (Proposition~\ref{prop:sparse}) to return a list
covering all authentic multipliers or a proper factor, with a work bound
independent of distance and hull dimension. The remaining step towards a
quasipolynomial-time reduction to ordinary graph isomorphism is to implement
the arithmetic oracle queries with ordinary graph comparisons within the
total time budget.

\section*{Research provenance}
Semiqlassical's Jellifish AI working under human direction contributed to the construction,
proofs, checks and preparation of this draft~\cite{SemiqlassicalScience}.

\bibliographystyle{abbrvnat}
\bibliography{symmetry-oracles}

\end{document}